\documentclass[11pt]{article}
\usepackage[letterpaper,margin=1in]{geometry}
\usepackage{amsmath,amssymb,amsthm,algorithm,enumitem,url,graphicx}
\usepackage[noend]{algpseudocode}
\usepackage{tikz}
\usetikzlibrary{patterns,decorations.pathreplacing}
\let\bmsubsection\subsection
\newif\ifshowchanges
\showchangesfalse
\definecolor{darkred}{RGB}{139,0,0}
\definecolor{darkblue}{RGB}{0,0,139}
\ifshowchanges
  \colorlet{chgcolor}{darkblue}
  \DeclareRobustCommand{\chg}[1]{\textcolor{darkblue}{#1}}
  \DeclareRobustCommand{\fix}[1]{\textcolor{darkblue}{#1}}
\else
  \colorlet{chgcolor}{black}
  \DeclareRobustCommand{\chg}[1]{#1}
  \DeclareRobustCommand{\fix}[1]{#1}
\fi

\theoremstyle{plain}
\newtheorem{theorem}{Theorem}[section]
\newtheorem{lemma}[theorem]{Lemma}
\newtheorem{corollary}[theorem]{Corollary}
\newtheorem{proposition}[theorem]{Proposition}
\theoremstyle{definition}
\newtheorem{definition}[theorem]{Definition}
\newtheorem{example}[theorem]{Example}
\theoremstyle{remark}
\newtheorem{remark}[theorem]{Remark}

\DeclareMathOperator{\Spec}{Spec}
\DeclareMathOperator{\DSpec}{DSpec}

\begin{document}
\begin{center}
{\Large\bfseries The Parameter $q(G)$ for Threshold Graphs: A Complete Characterization via Creation Sequences\par}
\bigskip
L.\ Emilio Allem$^1$\quad Shaun M.\ Fallat$^2$\quad Luciano N.\ Grippo$^3$\quad Johnna Parenteau$^2$\quad Lucas S.\ Sibemberg$^1$
\par\medskip\small
$^1$Institute of Mathematics and Statistics, Universidade Federal do Rio Grande do Sul (UFRGS), Porto Alegre, Brazil\par
$^2$Department of Mathematics and Statistics, University of Regina, Regina, Saskatchewan, Canada\par
$^3$Universidad Nacional de General Sarmiento (UNGS) and CONICET, Argentina\par
\medskip
Shaun M.\ Fallat (\texttt{shaun.fallat@uregina.ca})
\end{center}
\begin{abstract}
In this paper, we obtain a complete characterization of the minimum number of distinct eigenvalues, denoted by $q(G)$, of threshold graphs in terms of the binary (or creation) sequence. It is known that every threshold graph satisfies $q(G)\leq 4$. First, we characterize the threshold graphs that satisfy $q(G)=2$. We also prove that if $q(G)>2$ and $G$ has at most one pendant vertex, then $q(G)=3$. Finally, for the case where a threshold graph $G$ contains at least two pendant vertices, we characterize the graphs with $q(G)=3$ and those with $q(G)=4$. As a byproduct of our proofs, we show that, for every connected threshold graph $G$, any set of $q(G)$ real numbers is the set of distinct eigenvalues of some real symmetric matrix whose graph is $G$.
\par\medskip\noindent\textbf{Keywords:} threshold graphs \textbar{} minimum number of distinct eigenvalues \textbar{} eigenvalues \textbar{} symmetric matrices \textbar{} orthogonal matrices \textbar{} matrix bordering \textbar{} totally nonzero eigenvectors
\par\smallskip\noindent\textbf{MSC:} 05C50, 15A18
\par\smallskip\noindent\textbf{Funding:} CNPq, Grant/Award Number: 408180/2023-4; FAPERGS, Grant/Award Numbers: 24/2551-0002361-5, 25/2551-0002908-2, 26/2551-9000451-9; NSERC Discovery Research Grant, Grant/Award Number: RGPIN--2025-05272; NSERC PGSD scholarship; University of Regina.
\end{abstract}
\section{Introduction}

Let $G$ be a simple graph with vertex set $V=\{v_1,\ldots,v_n\}$ and edge set $E$. We associate with $G$ the following set of real $n\times n$ symmetric matrices:
\[
S(G)=\left\{A \in \mathbb{R}^{n \times n} : A=A^{\top} \text{ and } a_{ij}\neq 0 \Longleftrightarrow \{v_i,v_j\}\in E \text{ for all } i\neq j\right\}.
\]
In other words, the off-diagonal nonzero entries of a matrix $A \in S(G)$ correspond precisely to the edges of $G$, while the diagonal entries can be chosen arbitrarily. For a square matrix $A$, let $\DSpec(A)$ denote the set of distinct eigenvalues of $A$, and let $q(A)=|\DSpec(A)| $. We define
\[
q(G)=\min\{q(A): A\in S(G)\}.
\]

 The parameter $q(G)$, defined as the minimum number of distinct eigenvalues among all real symmetric matrices whose graph is $G$, has been extensively studied for a variety of graph classes. Trees have received particular attention since the foundational work of Parter~\cite{Parter60} and Wiener~\cite{WIENER1984}, followed by significant contributions by Leal Duarte, Johnson, and collaborators (see, e.g.,~\cite{ParterWiener03,JOHNSON20027,DUARTE1989173,leal2002minimum}). A comprehensive treatment can be found in the monograph by Johnson and Saiago~\cite{2018eigenvalues}.

Beyond trees, exact values and bounds for $q(G)$ have been established for several graph families, including complete bipartite graphs, cycles, joins, and certain regular graphs~\cite{F2013,barrett2017generalizations,levene2022orthogonal, barrett2023regular}. For a broader overview of the parameter and its connections to inverse eigenvalue problems, we refer the reader to the monograph by Hogben, Lin, and Shader~\cite{hogben2022inverse}.

However, the value of $q(G)$ is known for every graph in the class only for a few classes of graphs. In 2013, Ahmadi \emph{et al.}~\cite{F2013} established that $q(P_n)=n$ for paths, that $q(C_n)=\lceil n/2\rceil$ for cycles and that, for complete bipartite graphs, $q(K_{m,n})=2$ if $m=n$ and $q(K_{m,n})=3$ otherwise. In 2018, Bjorkman \emph{et al.}~\cite{leslie2018} determined $q(G)$ for every connected graph with six vertices, the connected graphs with at most five vertices having been treated in~\cite{barrett2014small,BARRETT2020276}. In 2022, Johnson and Wakhare~\cite{johnson2022inverse} proved that $q(T)=\operatorname{diam}(T)+1$ for every linear tree $T$. Further classes of graphs for which $q(G)$ is known can be found, for example, in~\cite{leslie2018,fallat2024johnson}.

In this paper, we study $q(G)$ for threshold graphs, a classical graph class introduced independently by Chv\'atal and Hammer~\cite{CHVATAL1977145} and Henderson and Zalcstein~\cite{henderson1977graph}. Threshold graphs possess a rich combinatorial structure and arise naturally in a variety of applications, including computer science and psychology~\cite{mahadev1995threshold}.

A graph $G$ on $n$ vertices is called a \emph{threshold graph} if it can be constructed from the one-vertex graph by repeatedly adding either an \emph{isolated vertex}, adjacent to no previous vertex, or a \emph{dominating vertex}, adjacent to all previous vertices. If $v_1,\dots,v_n$ are the vertices of $G$ in the order of the construction, the \emph{creation sequence} (or \emph{binary sequence}) of $G$ is the vector $(b_1,\dots,b_n)\in\{0,1\}^n$ in which $b_i=1$ if $v_i$ is a dominating vertex and $b_i=0$ otherwise, so that $b_1=0$. If $G$ is connected and has at least two vertices, then $b_n=1$. Grouping consecutive equal entries, we write
\[
G=0^{m_t}1^{c_t}0^{m_{t-1}}1^{c_{t-1}}\cdots 0^{m_1}1^{c_1},
\]
where $m_i,c_i \geq 1$ for all $i$, and $t$ is the number of blocks of dominating vertices. The blocks are numbered from the end of the sequence, so that $1^{c_1}$ is the last block. 
The only connected threshold graph that is not of this form is the one-vertex graph, whose creation sequence is $0$ and which satisfies $q(G)=1$. \chg{A threshold graph $G$ that is not connected consists of a connected threshold graph $H$ and isolated vertices, and it is easy to obtain that $q(G)=q(H)$.}

 The study of $q(G)$ on threshold graphs has seen substantial recent progress. Fallat and Mojallal~\cite{fallat2022minimum} established structural properties of connected threshold graphs with $q(G)=2$ and proved that
\[ 
q(G)\le \frac{|V(G)|}{4}+C,\]
for some absolute constant $C$. More recently, Allem \emph{et al.}~\cite{allem2025minimum} proved that $q(G)\le 4$, for every threshold graph $G$. An alternative proof was subsequently given by Breen, Fallat, and Parenteau~\cite{fallatParenteau_2026}, who also showed that, for connected threshold graphs with at least four vertices, the four distinct eigenvalues may be prescribed arbitrarily.

Since the bound $q(G)\le 4$ is best possible~\cite{fallat2022minimum}, a natural next step is to determine exactly which threshold graphs satisfy $q(G)=2$, $q(G)=3$, or $q(G)=4$. The main result of this paper completes this classification by determining $q(G)$ for every threshold graph directly from its creation sequence. \chg{As a consequence of our proofs, we also show that, for every connected threshold graph $G$, any set of $q(G)$ real numbers is the set of distinct eigenvalues of some matrix in $S(G)$.}

\begin{algorithm}[!ht]
\caption{The value of $q(G)$ for a connected threshold graph $G$ on at least two vertices.}\label{alg:q}
\begin{algorithmic}[1]
\Require the creation sequence $0^{m_t}1^{c_t}\cdots 0^{m_1}1^{c_1}$ of $G$
\Ensure $q(G)$
\If{$t=1$}
    \If{$m_1\leq c_1$}
        \State $q(G)=2$\Comment{Theorem~\ref{thm:fm54}}
    \Else
        \State $q(G)=3$\Comment{Theorem~\ref{thm:fm54}}
    \EndIf
\ElsIf{$t=2$}
    \If{$c_1\geq 2$}
        \If{$m_1\leq c_1-1$ and $m_1+m_2\leq c_1+c_2$}\label{line:cond2}
            \State $q(G)=2$\Comment{Theorem~\ref{thm:combinatorial-threshold}}
        \Else
            \State $q(G)=3$\Comment{Theorem~\ref{thm:nopendant}}
        \EndIf
    \ElsIf{$m_1=1$}
        \State $q(G)=3$\Comment{Theorem~\ref{thm:onependant}}
    \ElsIf{$c_2\geq 2$}
        \State $q(G)=3$\label{line:three2}\Comment{Theorem~\ref{thm:main}}
    \ElsIf{$m_2\leq 2$}
        \State $q(G)=3$\Comment{Theorem~\ref{thm:fm64}}
    \Else
        \State $q(G)=4$\label{line:fm4}\Comment{Theorem~\ref{thm:fm64}}
    \EndIf
\Else{~~$t \geq 3$}\label{line:tge3}
    \If{$c_1\geq 2$}
        \If{$\sum_{i=1}^{h}m_i\leq \sum_{i=1}^{h}c_i-1$ for every $1\leq h\leq t-1$ and $\sum_{i=1}^{t}m_i\leq \sum_{i=1}^{t}c_i$}\label{line:cond}
            \State $q(G)=2$\Comment{Theorem~\ref{thm:combinatorial-threshold}}
        \Else
            \State $q(G)=3$\Comment{Theorem~\ref{thm:nopendant}}
        \EndIf
    \ElsIf{$m_1=1$}
        \State $q(G)=3$\Comment{Theorem~\ref{thm:onependant}}
    \ElsIf{$c_2\geq 2$ or $m_2=1$}
        \State $q(G)=3$\label{line:three}\Comment{Theorem~\ref{thm:main}}
    \Else
        \State $q(G)=4$\label{line:four}\Comment{Theorem~\ref{thm:main}}
    \EndIf
\EndIf
\end{algorithmic}
\end{algorithm}

Algorithm~\ref{alg:q} summarizes the complete classification for the minimum number of distinct eigenvalues obtained by a connected threshold graph. Each line that assigns a value to $q(G)$ indicates, on its right, the result from which this value follows, and together these results determine $q(G)$ for every connected threshold graph. Theorems~\ref{thm:fm54} and~\ref{thm:fm64} are found in Fallat and Mojallal~\cite{fallat2022minimum} and are recalled in Section~\ref{sec:aux}, and the remaining results are proved in this paper.



We illustrate Algorithm~\ref{alg:q} with one of the two graphs on eight vertices for which Fallat and Mojallal~\cite{fallat2022minimum} left $q(G)$ undetermined.

\begin{figure}[ht]
\centering
\begin{tikzpicture}[x=1.15cm,y=1cm,
  dom/.style={circle,draw,fill=black,inner sep=0pt,minimum size=5.5pt},
  iso/.style={circle,draw,fill=white,inner sep=0pt,minimum size=5.5pt}]
\node[dom,label=left:{$v_5$}] (v5) at (0,0) {};
\node[dom,label=above:{$v_8$}] (v8) at (4.2,0) {};
\node[iso,label=above:{$v_3$}] (v3) at (2.1,1.7) {};
\node[iso,label=above:{$v_4$}] (v4) at (2.1,0.7) {};
\node[iso,label=above:{$v_1$}] (v1) at (2.1,-0.7) {};
\node[dom,label=below:{$v_2$}] (v2) at (2.1,-1.7) {};
\node[iso,label=right:{$v_6$}] (v6) at (5.3,0.7) {};
\node[iso,label=right:{$v_7$}] (v7) at (5.3,-0.7) {};
\foreach \x in {v1,v2,v3,v4} {\draw (v5)--(\x); \draw (v8)--(\x);}
\draw (v5)--(v8);
\draw (v1)--(v2);
\draw (v8)--(v6);
\draw (v8)--(v7);
\end{tikzpicture}
\caption{The threshold graph with creation sequence $01001001$. The vertex $v_i$ is the $i$th vertex of the creation sequence. The isolated vertices are drawn in white and the dominating vertices in black.}
\label{fig:fm}
\end{figure}
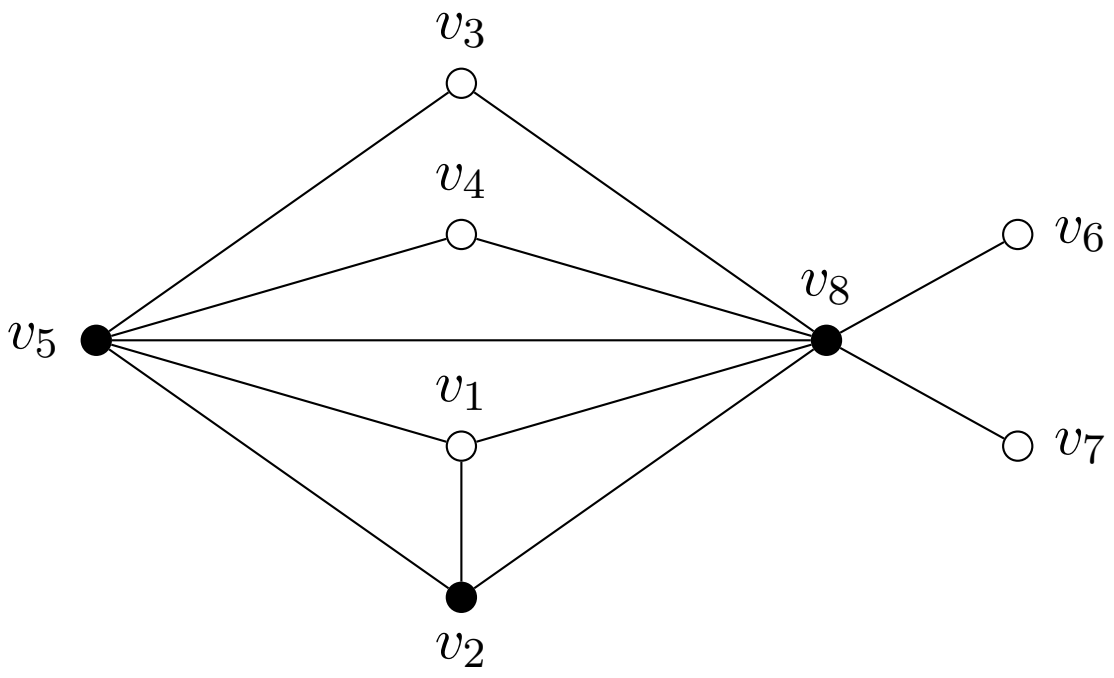

\begin{example}\label{ex:fm}
In~\cite[Section~11]{fallat2022minimum}, Fallat and Mojallal ``determine the values of $q(G)$ for all connected threshold graphs $G$ on 8 vertices with two exceptions''. The exceptions are the graphs with creation sequences $00011001$ and $01001001$, for which they obtained $q(G)\in\{3,4\}$. Breen, Fallat and Parenteau showed that the first graph satisfies $q(G)=3$~\cite[Example~3.2]{fallatParenteau_2026}.

Let $G$ be the second graph, which is depicted in Figure~\ref{fig:fm}. Grouping consecutive equal entries, we write its creation sequence as $0^{1}1^{1}0^{2}1^{1}0^{2}1^{1}$, so that $t=3$, $m_3=1$, $c_3=1$, $m_2=2$, $c_2=1$, $m_1=2$ and $c_1=1$. Since $c_1=c_2=1$ and $m_1,m_2\geq 2$, Algorithm~\ref{alg:q} reaches line~\ref{line:four} and gives $q(G)=4$. This is the case that remained open, and it completes the determination of $q(G)$ for the connected threshold graphs with eight vertices.
\end{example}

In the aforementioned classes, $q(G)$ is determined by a single parameter of the graph, such as the number of vertices, the sizes of the parts or the diameter. In contrast, the three values $2$, $3$ and $4$ of $q(G)$ all occur among threshold graphs, and which of them occurs depends on combinatorial conditions on the creation sequence.

The paper is organized as follows. In Section~\ref{sec:aux}, we recall the known results on $q(G)$ that we use and collect auxiliary results on orthogonal matrices with a prescribed pattern of zero entries. In Section~\ref{sec:q2} we use these auxiliary results to characterize, in terms of the creation sequence, the connected threshold graphs with $q(G)=2$. In Section~\ref{sec:four}, we prove that every connected threshold graph admits a matrix with at most four distinct eigenvalues, with prescribed values, in which the second smallest of these values is a simple eigenvalue with a totally nonzero eigenvector. This is a variant of the results of Breen, Fallat, and Parenteau~\cite{fallatParenteau_2026} in which the eigenvalue with a totally nonzero eigenvector is simple. In Section~\ref{sec:atmostone}, we derive from this result that $q(G)\leq 3$ for every connected threshold graph with at most one pendant vertex. Finally, in Section~\ref{sec:q4}, we characterize the threshold graphs with $q(G)=4$.


\section{Background and auxiliary results}\label{sec:aux}

In this section, we collect known terms and results that are used in the paper. Section~\ref{sec:known} contains the known results on $q(G)$ that are used in Algorithm~\ref{alg:q} and in our proofs. Section~\ref{sec:ortho} contains auxiliary results on orthogonal matrices with a prescribed pattern of zero entries, which are used in Section~\ref{sec:q2}.

\subsection{Known results on $q(G)$}\label{sec:known}

We start with a lower bound from Ahmadi \emph{et al.}~\cite{F2013}, which holds for every connected graph.

\begin{theorem}[{\cite[Theorem~3.2]{F2013}}]\label{thm:ahmadi}
If there are vertices $u$, $v$ in a connected graph $G$ at distance $d$ and the path of length $d$ from $u$ to $v$ is unique, then $q(G)\geq d+1$.
\end{theorem}

A pendant vertex of a connected graph with at least three vertices is at a distance of two from some vertex, and the path of length two between them is unique. Hence, Theorem~\ref{thm:ahmadi} implies that $q(G)\geq 3$ for every connected graph $G$ with at least three vertices and a pendant vertex (see also~\cite[Lemma~4.1]{F2013}).



For threshold graphs, we use three results of Fallat and Mojallal~\cite{fallat2022minimum}. Their characterization of the threshold graphs with $q(G)=2$ in terms of a matrix with orthogonal columns is stated in Section~\ref{sec:q2} as Theorem~\ref{thm:41-autonomous}, where the required notation is introduced. The next two statements determine $q(G)$ for particular threshold graphs. We quote them with their notation, in which a creation sequence is written as a vector and $G\cong(b_1,\ldots,b_n)$ means that $G$ is the threshold graph with creation sequence $(b_1,\ldots,b_n)$.

\begin{theorem}[{\cite[Theorem~5.4]{fallat2022minimum}}]\label{thm:fm54}
Let $G\cong(\underbrace{0,\ldots,0}_{k_1},\underbrace{1,\ldots,1}_{t_1})$, where $t_1,k_1\geq 1$. If $k_1\leq t_1$, then $q(G)=2$; otherwise $q(G)=3$.
\end{theorem}

The next result gave the first threshold graphs with $q(G)=4$, and it shows that the bound $q(G)\leq 4$ is tight.

\begin{theorem}[{\cite[Theorem~6.4]{fallat2022minimum}}]\label{thm:fm64}
Let $G\cong(\underbrace{0,\ldots,0}_{k_1},1,\underbrace{0,\ldots,0}_{k_2},1)$ be a threshold graph of order $n\geq 5$ with $k_1\geq 1$ and $k_2\geq 0$. Then
\[
q(G)=\begin{cases}
3 & \text{if } k_1\in\{1,2\} \text{ or } k_2\in\{0,1\},\\
4 & \text{otherwise.}
\end{cases}
\]
\end{theorem}

In the notation of the Introduction, the graph of Theorem~\ref{thm:fm54} has a creation sequence $0^{m_1}1^{c_1}$ with $m_1=k_1$ and $c_1=t_1$, which is the case $t=1$. For $t_1=1$, this graph is the star $K_{1,k_1}$, and the theorem gives $q(K_{1,k_1})=3$ for $k_1\geq 2$. For $k_2\geq 1$, the graph of Theorem~\ref{thm:fm64} has the  creation sequence $0^{m_2}10^{m_1}1$ with $m_2=k_1$ and $m_1=k_2$, which is the case $t=2$ and $c_1=c_2=1$. By Theorem~\ref{thm:fm64}, such a graph with at least five vertices satisfies $q(G)=4$ if $m_2\geq 3$ and $m_1\geq 2$, and satisfies $q(G)=3$ otherwise.


\subsection{Orthogonal matrices with a prescribed pattern of zero entries}\label{sec:ortho}

In this section, we construct orthogonal matrices whose columns have prescribed supports, using two column operators of Cheon \emph{et al.}~\cite{cheon1999possible}.

\begin{definition}
The \emph{support} of a vector $v\in\mathbb{R}^n$ is $\operatorname{supp}(v)=\{i\in\{1,\dots,n\}: v_i\neq 0\}$, and $v$ has \emph{full support} if $\operatorname{supp}(v)=\{1,\dots,n\}$.
\end{definition}

\begin{definition}
Let $0\leq N_1\leq\cdots\leq N_k\leq n$ be integers. Pairwise orthogonal vectors $v_1,\dots,v_k\in\mathbb{R}^n$ have a \emph{nested pattern} $(N_1,\dots,N_k)$ if $\operatorname{supp}(v_i)=\{1,\dots,N_i\}$ for $1\leq i\leq k$.
\end{definition}

For integers $N_1\leq\cdots\leq N_k$, we denote by $M_1<\cdots<M_t$ their distinct values, by $m_h$ the number of indices $i$ with $N_i=M_h$, and we set $L_h=m_1+\cdots+m_h$ for $1\leq h\leq t$, so that $L_t=k$.

In the next two definitions, $P$ is an $s\times s$ orthogonal matrix with columns $p_1,\dots,p_s$.

\begin{definition}[Extension operator]
Let $A=\begin{pmatrix}a&b\\ c&d\end{pmatrix}$ be a $2\times 2$ orthogonal matrix with no zero entries. For $1\leq i\leq s$, the matrix $D_i(P)$ is the $(s+1)\times(s+1)$ matrix with columns
\[
p_1',\dots,p_{i-1}',\ \begin{pmatrix}a p_i\\ c\end{pmatrix},\ \begin{pmatrix}b p_i\\ d\end{pmatrix},\ p_{i+1}',\dots,p_s',
\]
where $p_j'=\begin{pmatrix}p_j\\ 0\end{pmatrix}$ for $j\neq i$.
\end{definition}

\begin{definition}[Column rotation]
For $1\leq i<j\leq s$ and a real number $\theta$, the matrix $R_{i,j}(\theta)$ is obtained from the $s\times s$ identity matrix by placing the entries of
\[
A_\theta=\begin{pmatrix}\cos\theta&-\sin\theta\\ \sin\theta&\cos\theta\end{pmatrix}
\]
in the rows and columns $i$ and $j$. Thus $PR_{i,j}(\theta)$ is obtained from $P$ by replacing the pair of columns $(p_i,p_j)$ with $(p_i,p_j)A_\theta$.
\end{definition}

The next two lemmas are due to Cheon \emph{et al.}~\cite{cheon1999possible}.

\begin{lemma}\label{lem: operator D_i}
If $P$ is an $s\times s$ orthogonal matrix, then $D_i(P)$ is an $(s+1)\times (s+1)$ orthogonal matrix.
\end{lemma}

\begin{lemma}\label{lem: rotation R_j}
Let $P$ be an $s\times s$ orthogonal matrix. If columns $i$ and $j$ have no zero entries in a common row, then there exists $\theta \in \left(-\frac{\pi}{2},\, \frac{\pi}{2}\right)$ such that $PR_{i,j}(\theta)$ is an $s\times s$ orthogonal matrix whose columns $i$ and $j$ have no zero entries.
\end{lemma}

Applying Lemmas~\ref{lem: operator D_i} and~\ref{lem: rotation R_j} repeatedly, Cheon \emph{et al.}~\cite{cheon1999possible} obtained the following result.

\begin{corollary}\label{lem:full}
For each $m \geq 2$, there exists an $m\times m$ orthogonal matrix with no zero entries.
\end{corollary}

\begin{figure}[ht]
\centering
\begin{tikzpicture}[scale=0.8, transform shape]
\fill[gray!25] (0,2.6) rectangle (1.4,4);
\fill[gray!25] (1.4,1.4) rectangle (2.8,4);
\fill[gray!25] (3.8,0) rectangle (7.4,4);
\draw (0,0) rectangle (7.4,4);
\foreach \x in {1.4,2.8,3.8,5.2} {\draw (\x,0) -- (\x,4);}
\draw (0,2.6) -- (1.4,2.6);
\draw (1.4,1.4) -- (2.8,1.4);
\node at (0.7,1.3) {$0$};
\node at (2.1,0.7) {$0$};
\node at (3.3,2) {$\cdots$};
\node at (0.7,4.35) {$B^{(1)}$};
\node at (2.1,4.35) {$B^{(2)}$};
\node at (3.3,4.35) {$\cdots$};
\node at (4.5,4.35) {$B^{(t)}$};
\draw[decorate,decoration={brace,amplitude=5pt}] (0,4.75) -- (5.2,4.75) node[midway,above=6pt] {$B_t$};
\draw[<->] (0,-0.5) -- (1.4,-0.5); \node at (0.7,-0.95) {$m_1$};
\draw[<->] (1.4,-0.5) -- (2.8,-0.5); \node at (2.1,-0.95) {$m_2$};
\draw[<->] (3.8,-0.5) -- (5.2,-0.5); \node at (4.5,-0.95) {$m_t$};
\draw[<->] (5.2,-0.5) -- (7.4,-0.5); \node at (6.3,-0.95) {$M_t-L_t$};
\node[anchor=east] at (-0.3,2) {$P_t=$};
\draw[<->] (7.8,2.6) -- (7.8,4); \node[anchor=west] at (7.9,3.3) {$M_1$};
\draw[<->] (9.0,1.4) -- (9.0,4); \node[anchor=west] at (9.1,2.7) {$M_2$};
\draw[<->] (10.2,0) -- (10.2,4); \node[anchor=west] at (10.3,2) {$M_t$};
\end{tikzpicture}
\caption{The orthogonal matrix $P_t$ given by Theorem~\ref{thm:nested}. Its first $L_t$ columns form the matrix $B_t=\bigl[B^{(1)}\ \cdots\ B^{(t)}\bigr]$, where, for $1\leq h\leq t$, the block $B^{(h)}$ consists of $m_h$ columns with support $\{1,\dots,M_h\}$. The last $M_t-L_t$ columns have full support. The nonzero entries lie in the shaded regions.}
\label{fig:nested}
\end{figure}
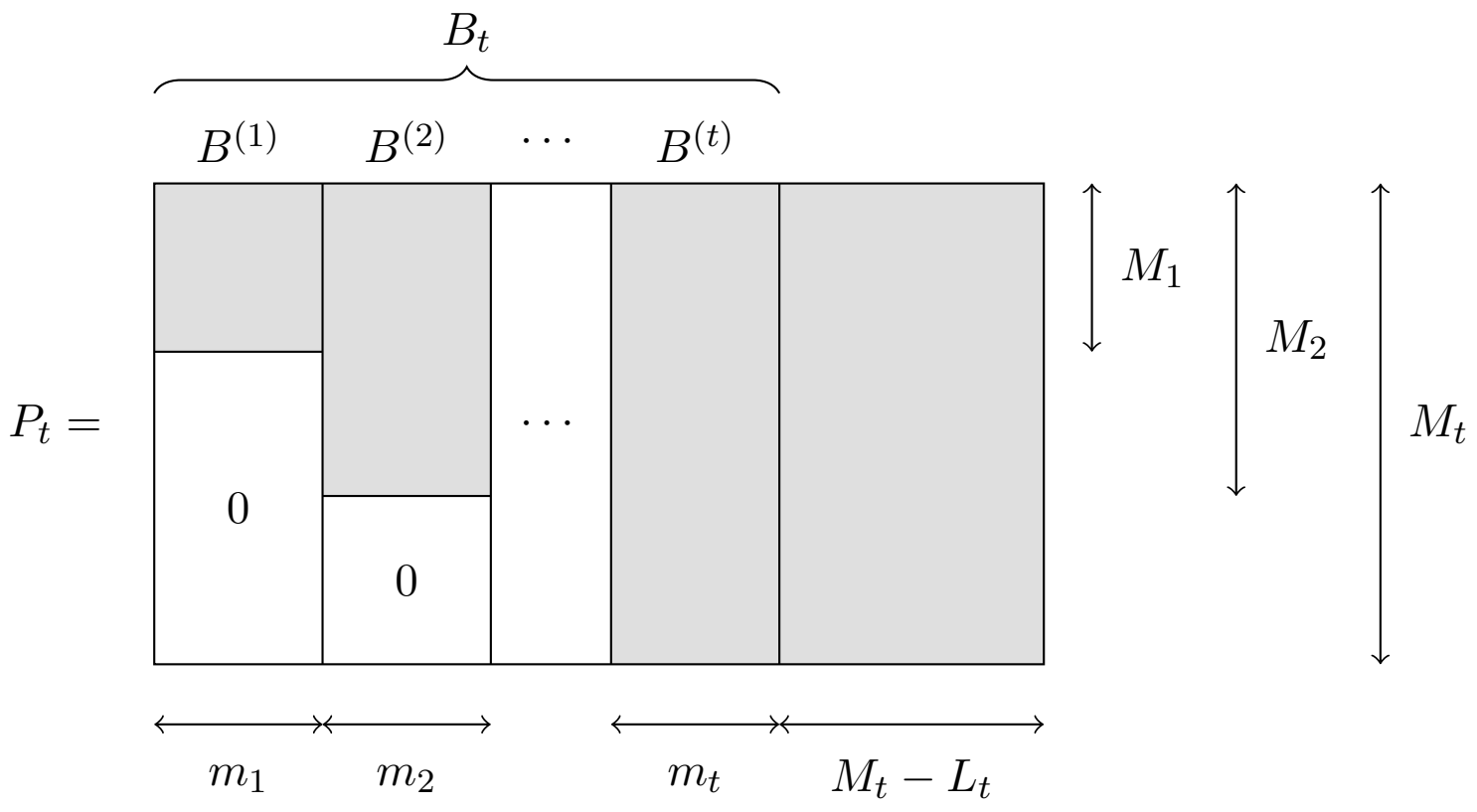

The main result of this section extends Corollary~\ref{lem:full} to nested patterns. Figure~\ref{fig:nested} shows the shape of the matrix it constructs.

\begin{theorem}\label{thm:nested}
Let $2\leq N_1\leq\cdots\leq N_k$ be integers. If $L_h\leq M_h-1$ for $1\leq h\leq t-1$ and $L_t\leq M_t$, then there is an $M_t\times M_t$ orthogonal matrix whose first $L_t$ columns have nested pattern $(N_1,\dots,N_k)$ and whose last $M_t-L_t$ columns have full support.
\end{theorem}

\begin{proof}
We proceed by induction on $t$. If $t=1$, then $N_i=M_1\geq 2$ for every $i$. By Corollary~\ref{lem:full}, there is an $M_1\times M_1$ orthogonal matrix with no zero entries. Since $L_1\leq M_1$, its first $L_1$ columns have nested pattern $(N_1,\dots,N_k)$, and its last $M_1-L_1$ columns have full support.

Now let $t\geq 2$. The integers $N_1\leq\cdots\leq N_{L_{t-1}}$ have distinct values $M_1<\cdots<M_{t-1}$ and satisfy the hypotheses of the theorem with $t-1$ in place of $t$, because $L_h\leq M_h-1$ for $1\leq h\leq t-1$. By the induction hypothesis, there is an $M_{t-1}\times M_{t-1}$ orthogonal matrix $P_{t-1}$ whose first $L_{t-1}$ columns have nested pattern $(N_1,\dots,N_{L_{t-1}})$ and whose last $M_{t-1}-L_{t-1}\geq 1$ columns have full support. In particular, the column $L_{t-1}+1$ of $P_{t-1}$ has full support.

Let $Q=D_{L_{t-1}+1}^{\,M_t-M_{t-1}}(P_{t-1})$ be the matrix obtained by applying the operator $D_{L_{t-1}+1}$ to $P_{t-1}$ exactly $M_t-M_{t-1}$ times. By Lemma~\ref{lem: operator D_i}, the matrix $Q$ is an $M_t\times M_t$ orthogonal matrix. Its columns, depicted in Figure~\ref{fig:bloks}, are the following. The first $L_{t-1}$ columns are those of $P_{t-1}$ followed by $M_t-M_{t-1}$ zero entries, so they have nested pattern $(N_1,\dots,N_{L_{t-1}})$. The columns $L_{t-1}+1$ and $L_{t-1}+2$ have full support. For $1\leq j\leq M_t-M_{t-1}-1$, the column $L_{t-1}+2+j$ has exactly its last $j$ entries equal to zero. The last $M_{t-1}-L_{t-1}-1$ columns are the remaining columns of $P_{t-1}$ followed by $M_t-M_{t-1}$ zero entries.

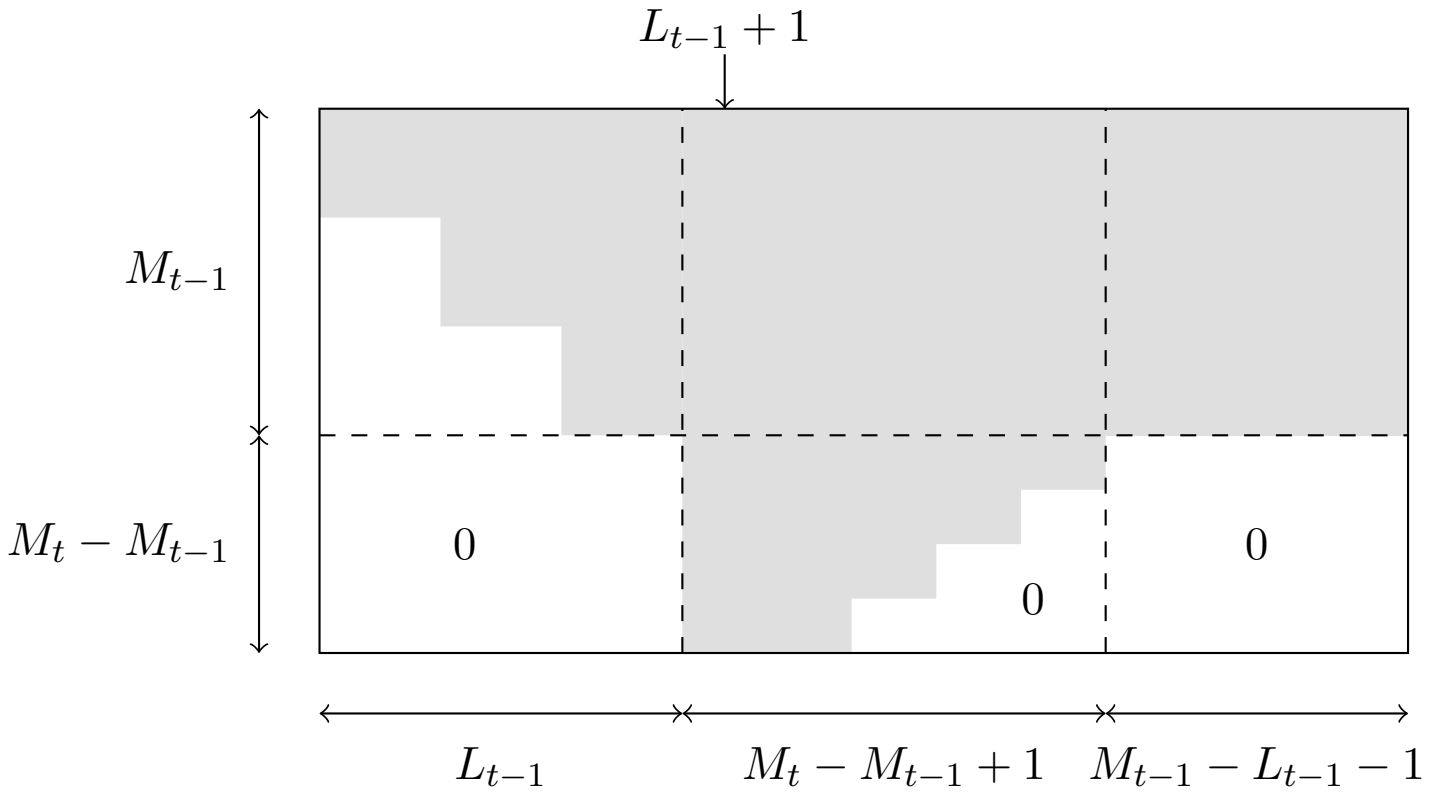
\begin{figure}[ht]
\centering
\begin{tikzpicture}[scale=0.8, transform shape]
\fill[gray!25] (0,4.5) -- (3,4.5) -- (3,1.8) -- (2,1.8) -- (2,2.7) -- (1,2.7) -- (1,3.6) -- (0,3.6) -- cycle;
\fill[gray!25] (3,0) -- (3,4.5) -- (6.5,4.5) -- (6.5,1.35) -- (5.8,1.35) -- (5.8,0.9) -- (5.1,0.9) -- (5.1,0.45) -- (4.4,0.45) -- (4.4,0) -- cycle;
\fill[gray!25] (6.5,1.8) rectangle (9,4.5);
\draw (0,0) rectangle (9,4.5);
\draw[dashed] (3,0) -- (3,4.5);
\draw[dashed] (6.5,0) -- (6.5,4.5);
\draw[dashed] (0,1.8) -- (9,1.8);
\node at (1.2,0.9) {$0$};
\node at (5.9,0.45) {$0$};
\node at (7.75,0.9) {$0$};
\node at (3.35,5.15) {$L_{t-1}+1$};
\draw[->] (3.35,4.95) -- (3.35,4.5);
\draw[<->] (0,-0.5) -- (3,-0.5); \node at (1.5,-0.95) {$L_{t-1}$};
\draw[<->] (3,-0.5) -- (6.5,-0.5); \node at (4.75,-0.95) {$M_t-M_{t-1}+1$};
\draw[<->] (6.5,-0.5) -- (9,-0.5); \node at (7.75,-0.95) {$M_{t-1}-L_{t-1}-1$};
\draw[<->] (-0.5,1.8) -- (-0.5,4.5); \node[anchor=east] at (-0.6,3.15) {$M_{t-1}$};
\draw[<->] (-0.5,0) -- (-0.5,1.8); \node[anchor=east] at (-0.6,0.9) {$M_t-M_{t-1}$};
\end{tikzpicture}
\caption{The matrix $Q=D_{L_{t-1}+1}^{\,M_t-M_{t-1}}(P_{t-1})$ in the proof of Theorem~\ref{thm:nested}. The nonzero entries lie in the shaded regions.}
\label{fig:bloks}
\end{figure}

We now remove the zero entries of the columns $L_{t-1}+3,\dots,M_t$. Let $z=L_{t-1}+1$. Starting with $P_t=Q$, for $i=z+2,\dots,M_t$, in this order, we apply
\[
P_t\leftarrow P_t\,R_{z,i}(\theta_i),
\]
where $\theta_i$ is given by Lemma~\ref{lem: rotation R_j}. The lemma applies because the column $z$ of $P_t$ has full support before each step, and after each step, the columns $z$ and $i$ have full support. Each step changes only the columns $z$ and $i$. Hence, at the end, $P_t$ is an $M_t\times M_t$ orthogonal matrix whose first $L_{t-1}$ columns are those of $Q$ and whose columns $z,\dots,M_t$ have full support.

Finally, $L_t=L_{t-1}+m_t\leq M_t$, so the columns $L_{t-1}+1,\dots,L_t$ of $P_t$ are among the columns $z,\dots,M_t$. They have support $\{1,\dots,M_t\}$, and $N_i=M_t$ for $L_{t-1}<i\leq L_t$. Therefore, the first $L_t$ columns of $P_t$ have a nested pattern $(N_1,\dots,N_k)$, and its last $M_t-L_t$ columns have full support.
\end{proof}


\section{Threshold graphs with $q(G)=2$}\label{sec:q2}

Let $G$ be a connected threshold graph with a creation sequence $0^{m_t}1^{c_t}\cdots 0^{m_1}1^{c_1}$, as defined in the Introduction, and let $M_i=c_1+\cdots+c_i$ for $1\leq i\leq t$. For a matrix $A\in S(G)$, we denote by $A(\overline{1},\overline{0})$ the submatrix of $A$ with rows indexed by the dominating vertices and columns indexed by the isolated vertices, as in~\cite{fallat2022minimum}.

We consider the vertices ordered in reverse according to this representation, that is, starting from the last block $0^{m_1}1^{c_1}$. With this ordering, the structure of a matrix $A\in S(G)$ becomes particularly transparent.

More precisely, the rows of $A(\overline{1},\overline{0})$ are partitioned according to the blocks $1^{c_1},\dots,1^{c_t}$, while the columns are partitioned according to the blocks $0^{m_1},\dots,0^{m_t}$. For each $1\le i\le t$, the columns corresponding to the $i$-th zero block have support equal to the first $M_i$ rows.

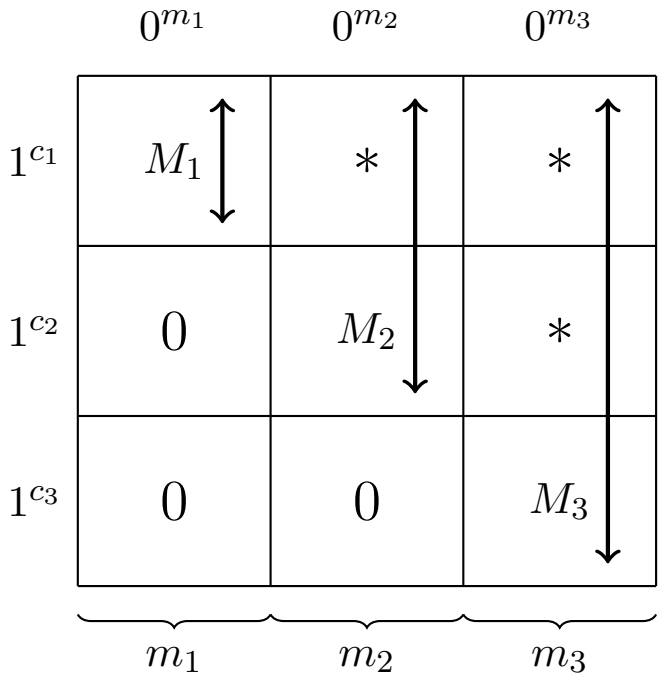
\begin{figure}[h]
\centering
\[
\begin{tikzpicture}[scale=0.75, transform shape]
\def\w{1.7}
\def\h{1.5}

\foreach \i in {0,1,2,3}{
  \draw (\i*\w,0) -- (\i*\w,3*\h);
  \draw (0,\i*\h) -- (3*\w,\i*\h);
}

\node at (0.5*\w,3*\h+0.45) {$0^{m_1}$};
\node at (1.5*\w,3*\h+0.45) {$0^{m_2}$};
\node at (2.5*\w,3*\h+0.45) {$0^{m_3}$};

\node[left] at (0,2.5*\h) {$1^{c_1}$};
\node[left] at (0,1.5*\h) {$1^{c_2}$};
\node[left] at (0,0.5*\h) {$1^{c_3}$};

\draw[<->,thick] (0.75*\w,2*\h+0.2) -- (0.75*\w,3*\h-0.2);
\node at (0.5*\w,2.5*\h) {$M_1$};

\draw[<->,thick] (1.75*\w,1*\h+0.2) -- (1.75*\w,3*\h-0.2);
\node at (1.5*\w,1.5*\h) {$M_2$};

\draw[<->,thick] (2.75*\w,0.2) -- (2.75*\w,3*\h-0.2);
\node at (2.5*\w,0.5*\h) {$M_3$};

\node at (1.5*\w,2.5*\h) {\Large $*$};
\node at (2.5*\w,2.5*\h) {\Large $*$};
\node at (2.5*\w,1.5*\h) {\Large $*$};

\node at (0.5*\w,1.5*\h) {\Large $0$};
\node at (0.5*\w,0.5*\h) {\Large $0$};
\node at (1.5*\w,0.5*\h) {\Large $0$};

\draw[decorate,decoration={brace,mirror}] (0,-0.25) -- (\w,-0.25);
\node at (0.5*\w,-0.65) {$m_1$};

\draw[decorate,decoration={brace,mirror}] (\w,-0.25) -- (2*\w,-0.25);
\node at (1.5*\w,-0.65) {$m_2$};

\draw[decorate,decoration={brace,mirror}] (2*\w,-0.25) -- (3*\w,-0.25);
\node at (2.5*\w,-0.65) {$m_3$};

\end{tikzpicture}
\]
\caption{Block structure of $A(\overline{1},\overline{0})$ for a threshold graph with $t=3$.}
\label{fig:block-structureexample}
\end{figure}

This structure, restricted to the submatrix $A(\overline{1},\overline{0})$, is illustrated in Figure~\ref{fig:block-structureexample} for the case $t=3$. In this representation, the matrix exhibits a block upper triangular form: the blocks below the diagonal are zero, while the diagonal blocks and the blocks above the diagonal have no zero entries. The vertical arrows indicate the values $M_i$, that is, the height of the support of the columns in each block.

We say that a matrix is \emph{column orthogonal} if its columns are pairwise orthogonal, which is the sense in which this term is used in~\cite{fallat2022minimum}. The threshold graphs considered in~\cite{fallat2022minimum} are connected and have at least two vertices because their creation sequences satisfy $b_1=0$ and $b_n=1$.

\begin{theorem}[{\cite[Theorem~4.1]{fallat2022minimum}}]\label{thm:41-autonomous}
For a connected threshold graph $G$ on at least two vertices, $q(G)=2$ if and only if there exists a matrix $A\in S(G)$ such that $A(\overline{1},\overline{0})$ is column orthogonal.
\end{theorem}

The following theorem extends Theorem~\ref{thm:41-autonomous} by adding a combinatorial condition that can be checked directly from the \chg{creation} sequence of \(G\). Therefore, for threshold graphs, the condition \(q(G)=2\) can be determined solely from the \chg{creation} sequence. We define the trace of a threshold graph to be the number of dominating vertices in its creation sequence.

\begin{theorem}\label{thm:combinatorial-threshold}
		Let $G=0^{m_t}1^{c_t}0^{m_{t-1}}1^{c_{t-1}}\cdots 0^{m_1}1^{c_1}$ be a connected threshold graph with trace $T$. Then, the following statements are equivalent:
		\begin{enumerate}
			\item $q(G)=2$.
			\item There exists a symmetric matrix $A \in S(G)$ such that $A(\overline 1,\, \overline 0)$ is column orthogonal.
			\item $\sum_{i = 1}^h m_i\le M_h -1$ for every $1\le h\le t-1$, and $\sum_{i = 1}^t m_i \le M_t$.
		\end{enumerate}
	\end{theorem}
	
	\begin{proof}
The equivalence between (1) and (2) follows from Theorem~\ref{thm:41-autonomous}.

For $(2)\Rightarrow(3)$, assume that there exists $A\in S(G)$ such that
$A(\overline{1},\overline{0})$ is column orthogonal.

By the ordering introduced above, the columns of $A(\overline{1},\overline{0})$ form an orthogonal family of nonzero vectors with nested supports. More precisely, they can be partitioned into blocks of sizes $m_1,\ldots,m_t$, where the columns in the $i$-th block have support of size $M_i$, with
\[
M_1 < M_2 < \cdots < M_t = T.
\]

If $t=1$, then all columns lie in $\mathbb{R}^{M_1}$, and orthogonality implies that
\[
m_1 \leq M_1.
\]

Assume now that $t\geq 2$. For $1\leq h \leq t-1$, the first $m_1+\cdots+m_h$ columns have support contained in $\{1,\ldots,M_h\}$. Moreover, since the supports are strictly nested, there exists at least one additional column whose support strictly contains $\{1,\ldots,M_h\}$ and therefore has a nonzero entry within these coordinates. Hence, the restriction to the first $M_h$ coordinates yields at least $m_1+\cdots+m_h+1$ mutually orthogonal nonzero vectors in $\mathbb{R}^{M_h}$. Consequently,
\[
m_1+\cdots+m_h+1 \leq M_h,
\]
that is,
\[
\sum_{i=1}^{h} m_i \leq M_h - 1.
\]

Finally, for $h=t$, all columns lie in $\mathbb{R}^{M_t}$, and therefore
\[
\sum_{i=1}^{t} m_i \leq M_t.
\]
Conversely, for $(3)\Rightarrow(2)$, assume that condition (3) holds. 
If $G=K_2$, then $T=n-T=1$ and we take $P_t=(1)$. Assume now that $G\neq K_2$. Let $N_1\leq\cdots\leq N_{n-T}$ be the integers in which each $M_h$ appears $m_h$ times. Their distinct values are $M_1<\cdots<M_t$, with multiplicities $m_1,\ldots,m_t$, so that the numbers $L_h$ of Section~\ref{sec:ortho} are $L_h=m_1+\cdots+m_h$ and condition (3) is the hypothesis of Theorem~\ref{thm:nested} for these integers. We have $N_1=M_1\geq 2$. Indeed, if $M_1=c_1=1$, then $t=1$, because otherwise condition (3) for $h=1$ would give $m_1\leq 0$, and then $m_1\leq M_1=1$, so that $G=K_2$.
By Theorem~\ref{thm:nested}, there exists an orthogonal matrix 
$P_t \in \mathbb{R}^{T \times T}$ whose first $L_t$ columns realize the nested pattern 
\[
(N_1,N_2,\ldots,N_{L_t}),
\]
where $L_t = \sum_{i=1}^t m_i = n-T$.

In both cases, the first $L_t$ columns of $P_t$ form a matrix $B_t\in\mathbb{R}^{T\times(n-T)}$, as depicted in Figure~\ref{fig:nested}, whose columns are orthogonal and have the required nested support pattern.

Define
\[
A =
\begin{pmatrix}
J_{T\times T} - I_{T\times T} & B_t \\[2mm]
B_t^{\!\top} & 0_{(n-T)\times(n-T)}
\end{pmatrix},
\]
\chg{where $J_{T\times T}$ is the $T\times T$ matrix with all entries equal to $1$.} Then $A \in S(G)$, and the submatrix $A(\overline{1},\overline{0}) = B_t$ is column orthogonal,
which proves (2).
		
	\end{proof}


\section{Threshold graphs with four prescribed eigenvalues}\label{sec:four}

In this section, we prove that every connected threshold graph admits a matrix with at most four distinct eigenvalues, with prescribed values, in which the second smallest of these values is a simple eigenvalue with a totally nonzero eigenvector. A vector is \emph{totally nonzero} if all its coordinates are nonzero; that is, if it has full support in the sense of Section~\ref{sec:ortho}. \chg{The main result of this section is the following.}

\begin{theorem}\label{thm:four}
Let $G$ be a connected threshold graph, and let $\lambda_1<\lambda_2<\lambda_3<\lambda_4$ be real numbers. Then there is a matrix in $S(G)$ whose distinct eigenvalues lie in $\{\lambda_1,\lambda_2,\lambda_3,\lambda_4\}$, and in which $\lambda_2$ is a simple eigenvalue with a totally nonzero eigenvector.
\end{theorem}

Theorem~\ref{thm:four} is a variant of two results from Breen, Fallat, and Parenteau~\cite[Theorems~3.1 and~3.5]{fallatParenteau_2026}. In their Theorem~3.1, the matrix has a totally nonzero eigenvector for an interior eigenvalue\chg{,} that is, for an eigenvalue that is neither the smallest nor the largest\chg{. In} their Theorem~3.5, the four values are prescribed. In Theorem~\ref{thm:four}, the values are prescribed, the eigenvalue $\lambda_2$ has a totally nonzero eigenvector, and, in addition, $\lambda_2$ is simple. The simplicity of $\lambda_2$ is used in Sections~\ref{sec:atmostone} and~\ref{sec:q4}. Some of the prescribed values may fail to be eigenvalues, meaning $\lambda_2$ is not necessarily an interior eigenvalue of \chg{this} matrix.

We fix some notation. For a graph $G$ and an integer $p\geq 0$, we write $G0^p1$ for the graph obtained from $G$ by adding $p$ isolated vertices and then one dominating vertex, and $G1$ when $p=0$. If $G$ is a connected threshold graph, then so is $G0^p1$. For a real symmetric matrix $A$, we denote by $\Spec(A)$ the multiset of eigenvalues of $A$, \chg{so} that $\DSpec(A)$ is the set of its elements. In a multiset, we write $\lambda^{[j]}$ for $j\geq 0$ copies of $\lambda$. Unions and differences of spectra are taken as multisets, so that $\Spec(A)\setminus\{\mu\}$ removes one copy of $\mu$.

\chg{Before proving} Theorem~\ref{thm:four}\chg{, we recall} the bordering of symmetric matrices\chg{, on which the proof relies}. Abiad \emph{et al.}~\cite{ABIAD2023104} define an \emph{$r$-bordering} of a symmetric $n\times n$ matrix $A$ as any symmetric $(n+r)\times(n+r)$ matrix $B$ that contains $A$ as its $n\times n$ trailing principal submatrix. We only use $r=1$. We write $m_A(\lambda)$ for the multiplicity of $\lambda$ as an eigenvalue of $A$, with $m_A(\lambda)=0$ when $\lambda$ is not an eigenvalue. Their Theorem~3.1 and Corollary~3.2 are the following.

\begin{theorem}[{\cite[Theorem~3.1 and Corollary~3.2]{ABIAD2023104}}]\label{thm:abiad}
Let $A$ be an $n\times n$ symmetric matrix and $A'$ a $1$-bordering of $A$. The following statements are equivalent:
\begin{enumerate}
\item[1.] $\mathcal{N}$ is the set of distinct eigenvalues $\lambda$ of $A'$ that satisfy $m_{A'}(\lambda)=m_A(\lambda)+1$, and $\mathcal{R}_0$ is the set of distinct eigenvalues $\lambda$ of $A$ that satisfy $m_{A'}(\lambda)=m_A(\lambda)-1$.
\item[2.] $A'=\begin{pmatrix}\alpha&\mathbf{b}^{\top}U_0^{\top}\\ U_0\mathbf{b}&A\end{pmatrix}$, where $k:=|\mathcal{R}_0|$, $U_0$ is an $n\times k$ matrix with $U_0^{\top}U_0=I_k$, and $U_0^{\top}AU_0$ is a $k\times k$ diagonal matrix $D_0$ with distinct eigenvalues equal to $\mathcal{R}_0$. Further, $\mathbf{b}\in\mathbb{R}^k$ is a nowhere zero vector so that the matrix
\[
B=\begin{pmatrix}\alpha&\mathbf{b}^{\top}\\ \mathbf{b}&D_0\end{pmatrix}
\]
has eigenvalues $\mathcal{N}$.
\end{enumerate}
If the above hold, then $A'$ is similar to a matrix of the form $D_{\mathcal{N}}\oplus D_1$ for some diagonal matrix $D_1$ via an orthogonal similarity using
\[
W=\begin{pmatrix}\mathbf{v}^{\top}&0\\ U_0V_0&U_1\end{pmatrix},
\]
where $V=\begin{pmatrix}\mathbf{v}^{\top}\\ V_0\end{pmatrix}\in\mathbb{R}^{|\mathcal{N}|\times|\mathcal{N}|}$ is an orthogonal matrix that satisfies $V^{\top}BV=D_{\mathcal{N}}$, and $U=\begin{pmatrix}U_0&U_1\end{pmatrix}$ is an orthogonal matrix that satisfies $U^{\top}AU=D_0\oplus D_1$.

Let $A$ be an $n\times n$ symmetric matrix, $\mathcal{R}$ the set of distinct eigenvalues of $A$, and $\mathcal{R}_0\subseteq\mathcal{R}$. If $\mathcal{N}$ is any set of $|\mathcal{R}_0|+1$ distinct real numbers which strictly interlaces $\mathcal{R}_0$, then there is a $1$-bordering $A'$ of $A$ so that for $\lambda\in\mathbb{R}$,
\[
m_{A'}(\lambda)=\begin{cases}
m_A(\lambda)-1&\text{if }\lambda\in\mathcal{R}_0,\\
m_A(\lambda)+1&\text{if }\lambda\in\mathcal{N},\\
m_A(\lambda)&\text{otherwise,}
\end{cases}
\]
where $m_{A'}(\lambda)=0$ means that $\lambda$ is not an eigenvalue of $A'$.
\end{theorem}

The last paragraph of Theorem~\ref{thm:abiad} is the corollary. For a $1$-bordering $A'$ of $A$, we refer to the sets of statement~1 as the sets $\mathcal{N}$ and $\mathcal{R}_0$ of this $1$-bordering. A set $\mathcal{N}$ of $k+1$ real numbers \emph{strictly interlaces} a set $\mathcal{R}_0$ of $k$ real numbers if, writing $\mathcal{R}_0=\{d_1,\ldots,d_k\}$ with $d_1<\cdots<d_k$ and $\mathcal{N}=\{r_1,\ldots,r_{k+1}\}$ with $r_1<\cdots<r_{k+1}$, we have
\begin{equation}\label{eq:interlacing}
r_1<d_1<r_2<d_2<\cdots<d_k<r_{k+1}.
\end{equation}
By the corollary, every set that strictly interlaces a set $\mathcal{R}_0$ of eigenvalues of $A$ is the set $\mathcal{N}$ of a $1$-bordering of $A$ with this $\mathcal{R}_0$. Conversely, the sets $\mathcal{N}$ and $\mathcal{R}_0$ of every $1$-bordering satisfy~\eqref{eq:interlacing}. Indeed, the matrix $B$ of statement~2 is a $1$-bordering of $D_0$ of the same form, with $U_0=I_k$, so that, by statement~1, no element of $\mathcal{R}_0$ is an eigenvalue of $B$ and every eigenvalue of $B$ is simple. Since $\mathcal{N}$ and $\mathcal{R}_0$ are the sets of eigenvalues of $B$ and of its principal submatrix $D_0$, Cauchy's interlacing inequalities~\cite{horn2012matrix} hold between them, and they are strict, which is~\eqref{eq:interlacing}. In each proof in which we use a $1$-bordering, we indicate its sets $\mathcal{R}_0$ and $\mathcal{N}$.

In statement~2 of Theorem~\ref{thm:abiad}, the columns of $U_0$ are eigenvectors of $A$; that is, $AU_0=U_0D_0$. In the remainder of this section, we write $X$, $X'$, and $X_0$ for the matrices $A$, $A'$, and $B$ of Theorem~\ref{thm:abiad}, and $w$ for the vector $\mathbf{b}$, because $A$ and $b$ denote other objects. We say totally nonzero instead of nowhere zero.

We use Theorem~\ref{thm:abiad} in the following form. Let $d_1<\cdots<d_k$ be real numbers, let $D_0=\operatorname{diag}(d_1,\ldots,d_k)$, let $X$ be a real symmetric matrix of order $n$ and let $U_0$ be an $n\times k$ matrix with orthonormal columns such that $XU_0=U_0D_0$. Let $\alpha$ be a real number, let $w=(w_1,\ldots,w_k)$ be a totally nonzero vector and let
\begin{equation}\label{eq:XX0}
X'=\begin{pmatrix}\alpha&w^{\top}U_0^{\top}\\ U_0w&X\end{pmatrix},\qquad X_0=\begin{pmatrix}\alpha&w^{\top}\\ w&D_0\end{pmatrix}.
\end{equation}
Let $\mathcal{R}_0=\{d_1,\ldots,d_k\}$ and let $\mathcal{N}$ be the set of eigenvalues of $X_0$. Then statement~2 of Theorem~\ref{thm:abiad} holds because $U_0^{\top}XU_0=D_0$. Hence $X'$ is a $1$-bordering of $X$ with sets $\mathcal{R}_0$ and $\mathcal{N}$, and these sets satisfy~\eqref{eq:interlacing}. Moreover, by the orthogonal similarity that follows statement~2, the matrix $X'$ is similar to $D_{\mathcal{N}}\oplus D_1$ and the matrix $X$ is similar to $D_0\oplus D_1$, where the diagonal entries of $D_{\mathcal{N}}$ are the elements of $\mathcal{N}$. This means that
\begin{equation}\label{eq:specX}
\Spec(X')=\bigl(\Spec(X)\setminus\mathcal{R}_0\bigr)\cup\mathcal{N}.
\end{equation}
The eigenvectors of $X'$ for the elements of $\mathcal{N}$ are described in the following remark. For $k=1$, they were described by Breen, Fallat and Parenteau~\cite[Remark~2.2]{fallatParenteau_2026}.

\begin{remark}\label{rem:eigvec}
In the notation of~\eqref{eq:XX0}, let $r\in\mathcal{N}$ and let $z_i=w_i/(r-d_i)$ for $1\leq i\leq k$, which is well defined because $r\notin\mathcal{R}_0$. Then $z=(1,z_1,\ldots,z_k)$ is a totally nonzero eigenvector of $X_0$ for $r$, and $\bigl(1,U_0(z_1,\ldots,z_k)^{\top}\bigr)$ is an eigenvector of $X'$ for $r$. Indeed, let $y=(y_0,y_1,\ldots,y_k)$ be a unit eigenvector of $X_0$ for $r$. For $1\leq i\leq k$, the coordinate of the equation $X_0y=ry$ that corresponds to $d_i$ is $w_iy_0+d_iy_i=ry_i$, so that $y_i=y_0z_i$. Since $y\neq 0$, this implies that $y_0\neq 0$. Hence $y=y_0z$, and $z$ is totally nonzero because $w$ is totally nonzero. Moreover, the vector $\bigl(y_0,U_0(y_1,\ldots,y_k)^{\top}\bigr)$ is, up to sign, a column of the matrix $W$ of Theorem~\ref{thm:abiad}. Hence it is an eigenvector of $X'$ for $r$, and it is equal to $y_0\bigl(1,U_0(z_1,\ldots,z_k)^{\top}\bigr)$.
\end{remark}

Our first application of Theorem~\ref{thm:abiad} and Remark~\ref{rem:eigvec} adds one dominating vertex.

\begin{lemma}\label{lem:border}
Let $G$ be a graph, let $A\in S(G)$, let $\mu$ be an eigenvalue of $A$ with a unit totally nonzero eigenvector $v$ and let $r_1<\mu<r_2$ be real numbers. Let $s=\sqrt{(\mu-r_1)(r_2-\mu)}$ and
\[
A'=\begin{pmatrix}r_1+r_2-\mu&s v^{\top}\\ s v&A\end{pmatrix}.
\]
Then $A'$ is a $1$-bordering of $A$ with sets $\mathcal{R}_0=\{\mu\}$ and $\mathcal{N}=\{r_1,r_2\}$. Moreover, $A'\in S(G1)$, $\Spec(A')=(\Spec(A)\setminus\{\mu\})\cup\{r_1,r_2\}$ and $\bigl(s,(\mu-r_1)v\bigr)$ is a totally nonzero eigenvector of $A'$ for $r_2$.
\end{lemma}

\begin{proof}
The matrix $A'$ is the matrix $X'$ of~\eqref{eq:XX0} for $X=A$, $k=1$, $U_0=v$, $d_1=\mu$, $\alpha=r_1+r_2-\mu$ and $w=(s)$. The hypotheses of~\eqref{eq:XX0} hold because $v$ is a unit eigenvector of $A$ for $\mu$ and $s>0$. In the corresponding matrix $X_0=\begin{pmatrix}r_1+r_2-\mu&s\\ s&\mu\end{pmatrix}$, the sum of the diagonal entries is $r_1+r_2$ and the determinant is
\[
(r_1+r_2-\mu)\mu-(\mu-r_1)(r_2-\mu)=r_1r_2,
\]
so that $\Spec(X_0)=\{r_1,r_2\}$. Hence $\mathcal{R}_0=\{\mu\}$ and $\mathcal{N}=\{r_1,r_2\}$. By Theorem~\ref{thm:abiad}, the matrix $A'$ is a $1$-bordering of $A$ with these sets, and~\eqref{eq:specX} is $\Spec(A')=(\Spec(A)\setminus\{\mu\})\cup\{r_1,r_2\}$. Remark~\ref{rem:eigvec} for $r=r_2$ implies that the vector $\bigl(1,\frac{s}{r_2-\mu}v\bigr)$ is an eigenvector of $A'$ for $r_2$. Multiplying it by $s$ and using $s^2=(\mu-r_1)(r_2-\mu)$, we obtain the eigenvector $\bigl(s,(\mu-r_1)v\bigr)$, which is totally nonzero because $v$ is totally nonzero. 
Since $sv$ is totally nonzero, it follows that the new vertex is adjacent to every vertex of $G$, and therefore $A'\in S(G1)$.
\end{proof}

Our second application adds $p\geq 1$ isolated vertices and one dominating vertex.

\begin{lemma}\label{lem:star}
Let $A$ be a real symmetric matrix of order $n$, let $\mu$ be an eigenvalue of $A$ with a unit eigenvector $v$, and let $p\geq 1$ be an integer. Let $f=\frac{1}{\sqrt p}\mathbf{1}_p$, where $\mathbf{1}_p$ is the vector of $\mathbb{R}^p$ with all coordinates equal to $1$, let $a$ and $c$ be real numbers with $\mu<a$, and let $b$ and $s$ be nonzero real numbers. Define
\begin{equation}\label{eq:A}
A'=\begin{pmatrix}c&bf^{\top}&sv^{\top}\\ bf&aI_p&0\\ sv&0&A\end{pmatrix},
\qquad
J=\begin{pmatrix}c&b&s\\ b&a&0\\ s&0&\mu\end{pmatrix}.
\end{equation}
Let $\mathcal{R}_0=\{\mu,a\}$ and let $\mathcal{N}$ be the set of eigenvalues of $J$. Then $\mathcal{N}$ has three elements $r_1<r_2<r_3$, which satisfy
\[
r_1<\mu<r_2<a<r_3,
\]
and the following hold.
\begin{enumerate}
\item[(i)] The matrix $A'$ is a $1$-bordering of $aI_p\oplus A$ with sets $\mathcal{R}_0$ and $\mathcal{N}$, and $\Spec(A')=\{a^{[p-1]}\}\cup(\Spec(A)\setminus\{\mu\})\cup\mathcal{N}$, where one copy of $\mu$ is removed.
\item[(ii)] If $\lambda\in\mathcal{N}$, then
\begin{equation}\label{eq:eigvec}
y=\Bigl(1,\ \tfrac{b}{\lambda-a}f,\ \tfrac{s}{\lambda-\mu}v\Bigr)
\end{equation}
is an eigenvector of $A'$ for $\lambda$. If $v$ is totally nonzero, then so is $y$.
\item[(iii)] If $A\in S(G)$ for a graph $G$ and $v$ is totally nonzero, then $A'\in S(G0^p1)$.
\end{enumerate}
\end{lemma}

\begin{proof}
Let $X=aI_p\oplus A$. The vectors $(0,v)$ and $(f,0)$ are orthonormal eigenvectors of $X$ for $\mu$ and $a$, respectively, and $\mu<a$. Hence, $A'$ is the matrix $X'$ of~\eqref{eq:XX0} for this $X$, with $k=2$, $d_1=\mu$, $d_2=a$, $\alpha=c$, the matrix $U_0$ with columns $(0,v)$ and $(f,0)$, and $w=(s,b)$, which is totally nonzero. Indeed, we have $U_0w=(bf,sv)$. The corresponding matrix $X_0$ is obtained from $J$ by exchanging its last two rows and columns, so that $X_0$ and $J$ have the same eigenvalues. By Theorem~\ref{thm:abiad}, the matrix $A'$ is a $1$-bordering of $X$ with sets $\mathcal{R}_0=\{\mu,a\}$ and $\mathcal{N}$. Since $\mathcal{N}$ strictly interlaces $\mathcal{R}_0$, it has three elements $r_1<r_2<r_3$, and~\eqref{eq:interlacing} is $r_1<\mu<r_2<a<r_3$. Since $\Spec(X)=\{a^{[p]}\}\cup\Spec(A)$, the expression of $\Spec(A')$ in (i) is~\eqref{eq:specX}.

To prove (ii), let $\lambda\in\mathcal{N}$. By Remark~\ref{rem:eigvec} with $z=\bigl(1,\frac{s}{\lambda-\mu},\frac{b}{\lambda-a}\bigr)$, the vector $\bigl(1,U_0(z_1,z_2)^{\top}\bigr)$, which is the vector $y$ of~\eqref{eq:eigvec}, is an eigenvector of $A'$ for $\lambda$. Its coordinates are $1$, $\frac{b}{(\lambda-a)\sqrt p}$ and the coordinates of $\frac{s}{\lambda-\mu}v$, which are nonzero when $v$ is totally nonzero.

To prove (iii), let $u$ be the vertex of the first row of $A'$. Each of the $p$ vertices of the block $aI_p$ is adjacent to $u$, because $b\neq 0$, and to no other vertex. The vertex $u$ is adjacent to every vertex of $G$, because $s\neq 0$ and $v$ is totally nonzero. The last $n$ rows and columns of $A'$ have the pattern of $A$. Hence $A'\in S(G0^p1)$.
\end{proof}

\begin{figure}[ht]
\centering
\begin{tikzpicture}[val/.style={draw,circle,minimum size=7mm,inner sep=1pt}]
\node[val,label=above:{$u$}] (u) at (0,1.5) {$c$};
\node[val] (x) at (-1.2,0) {$a$};
\node[val] (y) at (1.2,0) {$\mu$};
\draw (u) -- node[left,pos=0.45] {$b$} (x);
\draw (u) -- node[right,pos=0.45] {$s$} (y);
\end{tikzpicture}
\caption{The star of the matrix $J$ of~\eqref{eq:A}, rooted at its center $u$. Each vertex contains its diagonal entry and each edge is labeled with its weight.}
\label{fig:star}
\end{figure}
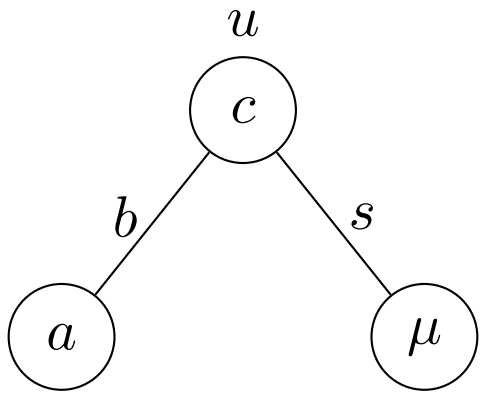

\chg{In Lemma~\ref{lem:star}, the set $\mathcal{N}$ is determined by $c$, $b$ and $s$. In the proof of Theorem~\ref{thm:four} we need the converse, that is, values of $c$, $b$ and $s$ for which $\mathcal{N}$ is a prescribed set. To obtain them,} we use the algorithm \texttt{Diagonalize} of Jacobs and Trevisan~\cite{JT2011}, in the version for symmetric matrices whose graph is a tree~\cite{livro}. For such a matrix $M$ and a real number $\lambda$, the application of \texttt{Diagonalize}$(M,-\lambda)$ produces a diagonal matrix that is congruent to $M-\lambda I$. By Sylvester's law of inertia, the number of zero entries of this diagonal matrix is the multiplicity of $\lambda$ as an eigenvalue of $M$~\cite[Theorem~3]{JT2011}. The graph \chg{of} $J$ is a star with three vertices, which is depicted in Figure~\ref{fig:star}. Its center $u$ is the vertex of the first row, and its two leaves have diagonal entries $a$ and $\mu$ and are joined to $u$ by edges of weights $b$ and $s$, respectively. Let $\lambda$ be a real number. In the application of \texttt{Diagonalize}$(J,-\lambda)$ to this star rooted at $u$, the leaves are assigned the values $a-\lambda$ and $\mu-\lambda$. If both values are nonzero, then $u$ is assigned the value
\begin{equation}\label{eq:du}
d_u(\lambda)=c-\lambda-\frac{b^2}{a-\lambda}-\frac{s^2}{\mu-\lambda}.
\end{equation}
If a leaf has the value $0$, then the algorithm redefines this value as $2$ and assigns to $u$ the value $-b^2/2$ or $-s^2/2$, according to whether the edge that joins this leaf to $u$ has weight $b$ or $s$. The value of the other leaf does not change.

The next result provides the values of $c$, $b$, and $s$ for which the set $\mathcal{N}$ of eigenvalues of $J$ is a prescribed set $\{r_1,r_2,r_3\}$ that strictly interlaces $\mathcal{R}_0=\{\mu,a\}$.

\begin{lemma}\label{lem:J}
Let $r_1<\mu<r_2<a<r_3$ be real numbers and let
\begin{equation}\label{eq:params}
\begin{gathered}
c=r_1+r_2+r_3-a-\mu,\\
b=\sqrt{\frac{(a-r_1)(a-r_2)(r_3-a)}{a-\mu}},\qquad s=\sqrt{\frac{(\mu-r_1)(r_2-\mu)(r_3-\mu)}{a-\mu}}.
\end{gathered}
\end{equation}
Then $b$ and $s$ are positive, and for these values of $c$, $b$ and $s$, the matrix $J$ of~\eqref{eq:A} satisfies $\Spec(J)=\{r_1,r_2,r_3\}$; that is, the set $\mathcal{N}$ of Lemma~\ref{lem:star} is $\{r_1,r_2,r_3\}$.
\end{lemma}

\begin{proof}
Since $r_1<\mu<r_2<a<r_3$, all the factors in the expressions of $b$ and $s$ in~\eqref{eq:params} are positive, such that $b$ and $s$ are well defined and positive. Let $P(x)=(x-r_1)(x-r_2)(x-r_3)$. By~\eqref{eq:params}, we have
\begin{equation}\label{eq:bsP}
b^2(a-\mu)=-P(a)\qquad\text{and}\qquad s^2(\mu-a)=-P(\mu).
\end{equation}

Next, let $\lambda$ be a real number different from $a$ and $\mu$. Applying \texttt{Diagonalize}$(J,-\lambda)$, both leaves have nonzero values, so that $\lambda$ is an eigenvalue of $J$ if and only if $d_u(\lambda)=0$. By~\eqref{eq:du}, we have
\begin{equation}\label{eq:cubic}
(a-\lambda)(\mu-\lambda)\,d_u(\lambda)=(a-\lambda)(\mu-\lambda)(c-\lambda)-b^2(\mu-\lambda)-s^2(a-\lambda).
\end{equation}
The right-hand side of~\eqref{eq:cubic} is a polynomial in $\lambda$ of degree three with leading coefficient $-1$, whose coefficient of $\lambda^2$ is $a+\mu+c$. By~\eqref{eq:params}, this coefficient is equal to $r_1+r_2+r_3$, and the same holds for the polynomial $-P(\lambda)$. Moreover, by~\eqref{eq:bsP}, the right-hand side of~\eqref{eq:cubic} is equal to $b^2(a-\mu)=-P(a)$ at $\lambda=a$ and to $s^2(\mu-a)=-P(\mu)$ at $\lambda=\mu$. Hence, the difference between this polynomial and $-P(\lambda)$ has degree at most one and vanishes at the distinct points $a$ and $\mu$. We conclude that
\[
(a-\lambda)(\mu-\lambda)\,d_u(\lambda)=-P(\lambda).
\]
This means that $d_u(\lambda)=0$ if and only if $\lambda\in\{r_1,r_2,r_3\}$, and none of these three numbers is $a$ or $\mu$. By Lemma~\ref{lem:star}\fix{, applied to the matrix $A=(\mu)$ with $v=(1)$ and $p=1$, for which $A'=J$}, neither $a$ nor $\mu$ is an eigenvalue of $J$, and we obtain $\Spec(J)=\{r_1,r_2,r_3\}$.
\end{proof}

We are now in a position to establish the main result of this section.

\begin{proof}[Proof of Theorem~\ref{thm:four}]
If $G=K_1$, take the matrix $(\lambda_2)$, whose eigenvector $(1)$ is totally nonzero. Suppose that $G$ has at least two vertices and let $T\geq 1$ be its trace. We build the matrix following the creation sequence of $G$. Let $G_0=K_1$ and, for $1\leq k\leq T$, let $G_k$ be the threshold graph given by the creation sequence of $G$ up to its $k$-th entry equal to $1$. Each $G_k$ is a connected threshold graph, and $G_T=G$ because the last vertex of $G$ is dominating. Moreover, for $1\leq k\leq T$ there is an integer $p_k\geq 0$ such that $G_k=G_{k-1}0^{p_k}1$.

Choose real numbers $\mu_0<\mu_1<\cdots<\mu_{T-1}$ in the interval $(\lambda_1,\lambda_2)$ and let $\mu_T=\lambda_2$, so that
\begin{equation}\label{eq:chain}
\lambda_1<\mu_0<\mu_1<\cdots<\mu_T=\lambda_2<\lambda_3<\lambda_4.
\end{equation}
We prove, by induction on $k$, that for every $0\leq k\leq T$, there is $A_k\in S(G_k)$ with $\DSpec(A_k)\subseteq\{\lambda_1,\mu_k,\lambda_3,\lambda_4\}$ in which $\mu_k$ is a simple eigenvalue with a totally nonzero eigenvector. For $k=T$, this is the statement of the theorem, because $\mu_T=\lambda_2$.

For $k=0$, we take $A_0=(\mu_0)$, whose eigenvector $(1)$ is totally nonzero. Let $1\leq k\leq T$, let $A_{k-1}$ be the matrix given by the induction hypothesis and let $v$ be a unit totally nonzero eigenvector of $A_{k-1}$ for $\mu_{k-1}$. Since $\mu_{k-1}$ is a simple eigenvalue of $A_{k-1}$, we have
\begin{equation}\label{eq:rest}
\Spec(A_{k-1})\setminus\{\mu_{k-1}\}\subseteq\{\lambda_1,\lambda_3,\lambda_4\},
\end{equation}
where the inclusion means that every element of the multiset on the left-hand side lies in the set on the right-hand side. In particular, by~\eqref{eq:chain}, the number $\mu_k$ is not an eigenvalue of $A_{k-1}$.

Suppose first that $p_k=0$. Let $A_k$ be the matrix given by Lemma~\ref{lem:border} for the matrix $A_{k-1}$, its eigenvalue $\mu_{k-1}$, the eigenvector $v$ and $(r_1,r_2)=(\lambda_1,\mu_k)$. Its hypothesis is $\lambda_1<\mu_{k-1}<\mu_k$, which holds by~\eqref{eq:chain}. The matrix $A_k$ is a $1$-bordering of $A_{k-1}$ with $\mathcal{R}_0=\{\mu_{k-1}\}$ and $\mathcal{N}=\{\lambda_1,\mu_k\}$. By Lemma~\ref{lem:border}, we have $A_k\in S(G_{k-1}1)=S(G_k)$, the eigenvalue $\mu_k$ of $A_k$ has a totally nonzero eigenvector, and
\[
\Spec(A_k)=(\Spec(A_{k-1})\setminus\{\mu_{k-1}\})\cup\{\lambda_1,\mu_k\}.
\]
By~\eqref{eq:rest}, we get $\DSpec(A_k)\subseteq\{\lambda_1,\mu_k,\lambda_3,\lambda_4\}$, and $\mu_k$ is a simple eigenvalue of $A_k$.

Suppose now that $p_k\geq 1$. We apply Lemma~\ref{lem:J} with $\mu_{k-1}$ as the number $\mu$, with $(r_1,r_2,r_3)=(\lambda_1,\mu_k,\lambda_4)$ and with $a=\lambda_3$. Its hypothesis is $\lambda_1<\mu_{k-1}<\mu_k<\lambda_3<\lambda_4$, which holds by~\eqref{eq:chain}. We obtain a real number $c$ and nonzero real numbers $b$ and $s$ for which the matrix $J$ of~\eqref{eq:A} satisfies $\Spec(J)=\{\lambda_1,\mu_k,\lambda_4\}$. Let $A_k$ be the matrix $A'$ of~\eqref{eq:A} for the matrix $A_{k-1}$, its eigenvalue $\mu_{k-1}$, the eigenvector $v$, the integer $p_k$, the value $a=\lambda_3$ and these values of $c$, $b$ and $s$. It is a $1$-bordering of $\lambda_3I_{p_k}\oplus A_{k-1}$ with $\mathcal{R}_0=\{\mu_{k-1},\lambda_3\}$ and $\mathcal{N}=\{\lambda_1,\mu_k,\lambda_4\}$. By Lemma~\ref{lem:star}(iii), we have $A_k\in S(G_{k-1}0^{p_k}1)=S(G_k)$. By Lemma~\ref{lem:star}(i),
\[
\Spec(A_k)=\{\lambda_3^{[p_k-1]}\}\cup(\Spec(A_{k-1})\setminus\{\mu_{k-1}\})\cup\{\lambda_1,\mu_k,\lambda_4\}.
\]
From~\eqref{eq:rest}, we have $\DSpec(A_k)\subseteq\{\lambda_1,\mu_k,\lambda_3,\lambda_4\}$, and $\mu_k$ is a simple eigenvalue of $A_k$. Since $\mu_k\in\mathcal{N}$, Lemma~\ref{lem:star}(ii) gives a totally nonzero eigenvector of $A_k$ for $\mu_k$. 
\end{proof}


\section{Threshold graphs with at most one pendant vertex}\label{sec:atmostone}

In this section, we apply Theorem~\ref{thm:four} to the connected threshold graphs with at most one pendant vertex. Let $G=0^{m_t}1^{c_t}0^{m_{t-1}}1^{c_{t-1}}\cdots 0^{m_1}1^{c_1}$ be a connected threshold graph with at least three vertices, written as in Theorem~\ref{thm:combinatorial-threshold}. A vertex of the block $0^{m_i}$ has degree $M_i=c_1+\cdots+c_i$, and every vertex of a block $1^{c_i}$ has degree at least two. Hence $G$ has no pendant vertex if and only if $c_1\geq 2$, and $G$ has exactly one pendant vertex if and only if $c_1=1$ and $m_1=1$.

\begin{theorem}\label{thm:nopendant}
Let $G=0^{m_t}1^{c_t}0^{m_{t-1}}1^{c_{t-1}}\cdots 0^{m_1}1^{c_1}$ be a connected threshold graph with $c_1\geq 2$, and let $\lambda_1<\lambda_2<\lambda_3$ be real numbers. Then there is a matrix in $S(G)$ whose distinct eigenvalues lie in $\{\lambda_1,\lambda_2,\lambda_3\}$. In particular, $q(G)\leq 3$, and $q(G)=3$ if and only if $G$ does not satisfy condition~(3) of Theorem~\ref{thm:combinatorial-threshold}.
\end{theorem}

\begin{proof}
Let $H=0^{m_t}1^{c_t}\cdots 0^{m_1}1^{c_1-1}$. Since $c_1\geq 2$, the graph $H$ is a connected threshold graph and $G=H1$. Fix a real number $\mu$ with $\lambda_1<\mu<\lambda_2$. By Theorem~\ref{thm:four}, applied to $H$ and to the four values $\lambda_1<\mu<\lambda_2<\lambda_3$, there is $A\in S(H)$ with $\DSpec(A)\subseteq\{\lambda_1,\mu,\lambda_2,\lambda_3\}$ in which $\mu$ is a simple eigenvalue with a unit totally nonzero eigenvector $v$. Let $A'$ be the matrix of Lemma~\ref{lem:border} for $A$, $\mu$, $v$, and $(r_1,r_2)=(\lambda_1,\lambda_2)$. It is a $1$-bordering of $A$ with $\mathcal{R}_0=\{\mu\}$ and $\mathcal{N}=\{\lambda_1,\lambda_2\}$. By Lemma~\ref{lem:border}, we have $A'\in S(H1)=S(G)$ and
\[
\Spec(A')=(\Spec(A)\setminus\{\mu\})\cup\{\lambda_1,\lambda_2\}.
\]
Since $\mu$ is a simple eigenvalue of $A$, it is not an eigenvalue of $A'$, and therefore $\DSpec(A')\subseteq\{\lambda_1,\lambda_2,\lambda_3\}$. This means that $q(G)\leq 3$, and the last assertion follows from Theorem~\ref{thm:combinatorial-threshold}.
\end{proof}

\begin{theorem}\label{thm:onependant}
Let $G=0^{m_t}1^{c_t}0^{m_{t-1}}1^{c_{t-1}}\cdots 0^{m_1}1^{c_1}$ be a connected threshold graph with at least three vertices such that $c_1=1$ and $m_1=1$. Then $q(G)=3$. Moreover, for any real numbers $\lambda_1<\lambda_2<\lambda_3$, there is a matrix in $S(G)$ whose set of distinct eigenvalues is $\{\lambda_1,\lambda_2,\lambda_3\}$ and in which each of $\lambda_1$, $\lambda_2$, and $\lambda_3$ has a totally nonzero eigenvector.
\end{theorem}

\begin{proof}
Since $G$ has at least three vertices, we have $t\geq 2$. Let $H=0^{m_t}1^{c_t}\cdots 0^{m_2}1^{c_2}$. Then $H$ is a connected threshold graph with at least two vertices and $G=H01$.

We begin by verifying the lower bound. The distance between the pendant vertex of $G$ and any vertex of $H$ is two, and the path of length two between them is unique, since it passes through the last vertex of $G$. By Theorem~\ref{thm:ahmadi}, it follows that $q(G)\geq 3$.

Next, let $\lambda_1<\lambda_2<\lambda_3$ be real numbers and fix real numbers $\mu$ and $a$ with $\lambda_1<\mu<\lambda_2<a<\lambda_3$. By Theorem~\ref{thm:four}, applied to $H$ and to the four values $\lambda_1<\mu<\lambda_2<\lambda_3$, there is $A\in S(H)$ with $\DSpec(A)\subseteq\{\lambda_1,\mu,\lambda_2,\lambda_3\}$ in which $\mu$ is a simple eigenvalue with a unit totally nonzero eigenvector $v$. We apply Lemma~\ref{lem:J} with $(r_1,r_2,r_3)=(\lambda_1,\lambda_2,\lambda_3)$ and the chosen $a$ with the hypothesis that $\lambda_1<\mu<\lambda_2<a<\lambda_3$. Thus, there exists a real number $c$ and nonzero real numbers $b$ and $s$ for which the matrix $J$ of~\eqref{eq:A} satisfies $\Spec(J)=\{\lambda_1,\lambda_2,\lambda_3\}$. Let $A'$ be the matrix of~\eqref{eq:A} for $A$, $\mu$, $v$, $p=1$, $a$, and these values of $c$, $b$, and $s$, which is a $1$-bordering of $aI_1\oplus A$ with $\mathcal{R}_0=\{\mu,a\}$ and $\mathcal{N}=\{\lambda_1,\lambda_2,\lambda_3\}$. By Lemma~\ref{lem:star}(i) and (iii), we have $A'\in S(H01)=S(G)$ and
\[
\Spec(A')=(\Spec(A)\setminus\{\mu\})\cup\{\lambda_1,\lambda_2,\lambda_3\}.
\]
Since $\mu$ is a simple eigenvalue of $A$, every element of $\Spec(A)\setminus\{\mu\}$ lies in $\{\lambda_1,\lambda_2,\lambda_3\}$, and therefore $\DSpec(A')=\{\lambda_1,\lambda_2,\lambda_3\}$. Each of $\lambda_1$, $\lambda_2$, and $\lambda_3$ lies in $\mathcal{N}$, so that Lemma~\ref{lem:star}(ii) gives a totally nonzero eigenvector of $A'$ for each of them. In particular, $q(G)\leq 3$, from which we conclude that $q(G)=3$.
\end{proof}


\section{A characterization of threshold graphs with $q(G)=4$}\label{sec:q4}

\chg{In this section, we determine the connected threshold graphs $G$ with $q(G)=4$. By Theorems~\ref{thm:nopendant} and~\ref{thm:onependant}, such a graph has at least two pendant vertices. Lemma~\ref{lem:rigidity} gives necessary conditions for a matrix to have at most three distinct eigenvalues when its graph has at least four vertices, one of which is adjacent to all the others and at least two of which are pendant. Proposition~\ref{prop:extension} applies it to threshold graphs.}

\begin{lemma}\label{lem:rigidity}
Let $B=
\left(
\begin{smallmatrix}
	\gamma&r^\top&s^\top\\
	r&D&0\\
	s&0&A
\end{smallmatrix}
\right),
$ where $D=\operatorname{diag}(d_1,\ldots,d_p)$, $p\ge2$, $A$ is a real symmetric matrix, and both $r$ and $s$ are totally nonzero. If $q(B)\le3$, then $B$ has exactly three distinct eigenvalues $\lambda_1<\lambda_2<\lambda_3$\chg{, and we have} $D=\lambda_2I_p$, $As=\lambda_2s$ \chg{and $\DSpec(A)\subseteq\{\lambda_1,\lambda_2,\lambda_3\}$}. Furthermore, every eigenvector of $B$ for $\lambda_2$ has a zero first coordinate.
\end{lemma}

\begin{proof}
	
Let $N$ be the order of $C=D\oplus A$, and let $w=\chg{(r,s)}$. Choose an orthogonal matrix $U=(U_0\ U_1)$ such that $U^\top C U=\Lambda_0\oplus\Lambda_1$ and $U^\top w=\chg{(\rho,0)}$, where $U_0\in\mathbb R^{N\times k}$, $\Lambda_0=\operatorname{diag}(\theta_1,\ldots,\theta_k)$ with $\theta_1<\cdots<\theta_k$ and $\{d_1,\ldots,d_p\}\subseteq\{\theta_1,\ldots,\theta_k\}$, $\Lambda_1$ is diagonal and $\rho$ is totally nonzero. \chg{Such a matrix exists. Indeed, for an eigenvalue $\theta$ of $C$, let $w_\theta$ be the orthogonal projection of $w$ onto the eigenspace of $C$ for $\theta$, so that $w$ is the sum of the vectors $w_\theta$ and every vector $x$ of this eigenspace satisfies $x^\top w=x^\top w_\theta$. Let $\theta_1<\cdots<\theta_k$ be the eigenvalues $\theta$ with $w_\theta\neq0$, where $k\geq1$ because $w\neq0$. Let the $j$th column of $U_0$ be $w_{\theta_j}/\|w_{\theta_j}\|$ and let $\rho=(\|w_{\theta_1}\|,\ldots,\|w_{\theta_k}\|)$. For each eigenvalue $\theta$ of $C$, choose an orthonormal basis of the subspace of the eigenspace for $\theta$ formed by the vectors that are orthogonal to $w_\theta$, and let the columns of $U_1$ be the vectors of these bases. Then $U$ is orthogonal and $U^\top w=(\rho,0)$, and $U^\top CU=\Lambda_0\oplus\Lambda_1$ with $\Lambda_1$ diagonal. Moreover, for $1\leq i\leq p$, the $i$th standard basis vector $e_i$ is an eigenvector of $C$ for $d_i$ and $e_i^\top w_{d_i}=e_i^\top w=r_i\neq0$, so that $d_i\in\{\theta_1,\ldots,\theta_k\}$.} In particular, $w=U_0\rho$. Thus $B$ is orthogonally similar to $J\oplus\Lambda_1$, where $J=
\left(
\begin{smallmatrix}
	\gamma&\rho^\top\\
	\rho&\Lambda_0
\end{smallmatrix}
\right)$.

The matrix $J$ is a $1$-bordering of $\Lambda_0$, and it has the form of statement~2 of Theorem~\ref{thm:abiad} with $U_0=I_k$ and $\mathbf{b}=\rho$, because $\theta_1<\cdots<\theta_k$ and the vector $\rho$ is totally nonzero. Hence its sets are $\mathcal{R}_0=\{\theta_1,\ldots,\theta_k\}$ and the set $\mathcal{N}$ of eigenvalues of $J$, and they satisfy~\eqref{eq:interlacing}, as observed after Theorem~\ref{thm:abiad}. In particular, $J$ has $k+1$ distinct eigenvalues. Since $B$ is orthogonally similar to $J\oplus\Lambda_1$, they are eigenvalues of $B$, so that $q(B)\geq k+1$. Since $q(B)\leq 3$, we have $k\leq 2$.

Suppose, towards a contradiction, \chg{that} $k=2$. The matrix $J$ has three eigenvalues satisfying $\eta_0<\theta_1<\eta_1<\theta_2<\eta_2$. \chg{Since $\eta_0$, $\eta_1$ and $\eta_2$ are eigenvalues of $B$ and $q(B)\leq3$, neither $\theta_1$ nor $\theta_2$ is an eigenvalue of $B$, and hence neither is an eigenvalue of $\Lambda_1$.} Therefore, $\theta_1$ and $\theta_2$ must be simple eigenvalues of $C$. Simplicity forces the $d_i$'s to be distinct. Since $p\ge2$, we must have $p=2$. Thus $\{d_1,d_2\}=\{\theta_1,\theta_2\}$. But then \chg{$\theta_1$ and $\theta_2$ are simple eigenvalues of $C$ whose eigenvectors are the multiples of $e_1$ and of $e_2$, in some order. Since $w=w_{\theta_1}+w_{\theta_2}$, the vector $w$ is a linear combination of $e_1$ and $e_2$, that is,} $w=\chg{(r,0)}$, contradicting $s\ne 0$. 

Thus $k=1$. Then, \chg{since $w=U_0\rho$,} $Cw=\theta_1 w$, which gives $D=\theta_1 I_p$ and $As=\theta_1 s$.

The matrix $J$ has eigenvalues $\eta_-<\chg{\theta_1}<\eta_+$. Moreover, $\theta_1$ is an eigenvalue of $B$\chg{, because its multiplicity as an eigenvalue of $C$ is at least $p\geq2$, so that it is an eigenvalue of $\Lambda_1$}. Hence, $B$ has exactly the three eigenvalues $\eta_-,\chg{\theta_1},\eta_+$, so $\chg{\theta_1}=\lambda_2$. \chg{Every eigenvalue of $A$ is an eigenvalue of $C$, that is, it is $\theta_1$ or an eigenvalue of $\Lambda_1$, and therefore it is an eigenvalue of $B$. Hence $\DSpec(A)\subseteq\{\lambda_1,\lambda_2,\lambda_3\}$.} Finally, if \(Bx=\lambda_2x\), a $D$ row gives $r_i x_1=0$. Since $r_i\ne 0$, we obtain $x_1=0$.
\end{proof}

\begin{proposition}\label{prop:extension}
Let $H$ be a \chg{connected} threshold graph \chg{with at least two vertices}, let \(p\ge2\), and put $G=\chg{H0^p1}$. Then, the following statements are equivalent\chg{:}
\begin{enumerate}
	\item $q(G)\le 3$.
	\item There exist \chg{$\lambda_1<\lambda_2<\lambda_3$} and $A\in\chg{S}(H)$ with $\DSpec(A)\subseteq\chg{\{\lambda_1,\lambda_2,\lambda_3\}}$ such that \chg{$\lambda_2$} has a totally nonzero eigenvector.
	\item $|V(H)|\le3$ or $H$ has at most one pendant vertex.
\end{enumerate}
\chg{Moreover, if these statements hold, then for any real numbers $\lambda_1<\lambda_2<\lambda_3$ there is a matrix in $S(G)$ whose set of distinct eigenvalues is $\{\lambda_1,\lambda_2,\lambda_3\}$.}
\end{proposition}

\begin{proof}
	
The implication \chg{$(1)\Rightarrow(2)$} follows from Lemma~\ref{lem:rigidity}. \chg{Indeed, let $B\in S(G)$ with $q(B)\leq3$. We order the vertices of $G$ so that the dominating vertex added last comes first, the $p$ isolated vertices added before it come next and the vertices of $H$ come last. Since these $p$ vertices are pairwise nonadjacent and not adjacent to the vertices of $H$, and the first vertex is adjacent to every other vertex, $B$ has the form of Lemma~\ref{lem:rigidity} with $A\in S(H)$. By Lemma~\ref{lem:rigidity}, statement 2 holds for the three distinct eigenvalues $\lambda_1<\lambda_2<\lambda_3$ of $B$, with the totally nonzero eigenvector $s$ of $A$ for $\lambda_2$.}

Let us prove $(2)\Rightarrow(1)$. Choose \chg{$\lambda_1<\lambda_2<\lambda_3$}, $A\in\chg{S}(H)$ and a unit totally nonzero vector $v$ such that $\DSpec(A)\subseteq\chg{\{\lambda_1,\lambda_2,\lambda_3\}}$ and \chg{$Av=\lambda_2v$}. Let $f=p^{-1/2}\mathbf1_p$, and let $\chg{\alpha=\lambda_1+\lambda_3-\lambda_2}$
and $\beta,\sigma>0$ \chg{with $\beta^2+\sigma^2=(\lambda_2-\lambda_1)(\lambda_3-\lambda_2)$}.

Define
\[
B=
\left(
\begin{smallmatrix}
	\alpha&\beta f^\top&\sigma v^\top\\
	\beta f&\chg{\lambda_2}I_p&0\\
	\sigma v&0&A
\end{smallmatrix}
\right).
\]
Then $B\in\chg{S}(G)$. Moreover, \chg{with $\rho=\sqrt{\beta^2+\sigma^2}$, the matrix $B$ is the matrix $X'$ of equation~\eqref{eq:XX0} for $X=\lambda_2I_p\oplus A$, $k=1$, $d_1=\lambda_2$, $w=(\rho)$ and $U_0=\rho^{-1}(\beta f,\sigma v)$, which is a unit eigenvector of $X$ for $\lambda_2$. By Theorem~\ref{thm:abiad},} $B$ is orthogonally similar to \chg{$J\oplus\lambda_2I_p\oplus\Lambda$},
where $J=
\left(
\begin{smallmatrix}
	\alpha&\rho\\
	\rho&\chg{\lambda_2}
\end{smallmatrix}
\right)$ and $\Lambda$ is diagonal with \chg{$\Spec(\Lambda)=\Spec(A)\setminus\{\lambda_2\}$},
where one copy of \chg{$\lambda_2$} is removed. \chg{Since $J$ has trace $\lambda_1+\lambda_3$ and determinant $(\lambda_1+\lambda_3-\lambda_2)\lambda_2-(\lambda_2-\lambda_1)(\lambda_3-\lambda_2)=\lambda_1\lambda_3$, its eigenvalues are $\lambda_1$ and $\lambda_3$, so that}
\[
\Spec(B)=
\chg{\{\lambda_1,\lambda_3\}\cup\{\lambda_2^{[p]}\}\cup\bigl(\Spec(A)\setminus\{\lambda_2\}\bigr)},
\]
and hence \chg{$\lambda_1$, $\lambda_2$ and $\lambda_3$} are the only distinct eigenvalues of $B$. Therefore $q(G)\le3$.

The implication \chg{$(3)\Rightarrow(2)$ holds for any real numbers $\lambda_1<\lambda_2<\lambda_3$, as we now verify.}

{\color{chgcolor}The creation sequence of $H$ ends with $1$. If $H$ has at least four vertices and its creation sequence ends with $001$, then the two vertices added by these two entries $0$ are adjacent only to the last vertex of $H$, so that $H$ has at least two pendant vertices, which contradicts statement 3. Hence the creation sequence of $H$ is $01$ or $001$, or it ends with $11$ or with $101$. In each case, $H=H'1$ or $H=H'01$ for a connected threshold graph $H'$, which is $K_1$ if the creation sequence of $H$ is $01$ or $001$, and whose creation sequence ends with $1$ otherwise.

Let $\lambda_1<\lambda_2<\lambda_3$ be real numbers and fix $\mu$ with $\lambda_1<\mu<\lambda_2$. By Theorem~\ref{thm:four}, applied to $H'$ and to the four values $\lambda_1<\mu<\lambda_2<\lambda_3$, there is $A_0\in S(H')$ with $\DSpec(A_0)\subseteq\{\lambda_1,\mu,\lambda_2,\lambda_3\}$ in which $\mu$ is a simple eigenvalue with a unit totally nonzero eigenvector $v$. Since $\mu$ is simple, every element of $\Spec(A_0)\setminus\{\mu\}$ lies in $\{\lambda_1,\lambda_2,\lambda_3\}$. If $H=H'1$, let $A$ be the matrix $A'$ of Lemma~\ref{lem:border} for $A_0$, $\mu$, $v$ and $(r_1,r_2)=(\lambda_1,\lambda_2)$. By Lemma~\ref{lem:border}, we have $A\in S(H)$ and $\Spec(A)=(\Spec(A_0)\setminus\{\mu\})\cup\{\lambda_1,\lambda_2\}$, so that $\DSpec(A)\subseteq\{\lambda_1,\lambda_2,\lambda_3\}$, and $A$ has a totally nonzero eigenvector for $\lambda_2$. If $H=H'01$, fix $a$ with $\lambda_2<a<\lambda_3$ and let $c$, $b$ and $s$ be the numbers given by Lemma~\ref{lem:J} for $\mu$, $a$ and $(r_1,r_2,r_3)=(\lambda_1,\lambda_2,\lambda_3)$. Let $A$ be the matrix $A'$ of~\eqref{eq:A} for $A_0$, $\mu$, $v$, $a$, these values of $c$, $b$ and $s$, and $1$ in place of $p$. By Lemma~\ref{lem:star}, we have $A\in S(H)$ and $\Spec(A)=(\Spec(A_0)\setminus\{\mu\})\cup\{\lambda_1,\lambda_2,\lambda_3\}$, so that $\DSpec(A)=\{\lambda_1,\lambda_2,\lambda_3\}$, and $A$ has a totally nonzero eigenvector for $\lambda_2$. These are the constructions of the proofs of Theorems~\ref{thm:nopendant} and~\ref{thm:onependant}, which also apply when $H'=K_1$.

Finally, if the three statements hold and $\lambda_1<\lambda_2<\lambda_3$ are real numbers, then statement 2 holds for $\lambda_1$, $\lambda_2$ and $\lambda_3$, and the matrix $B$ of the proof of $(2)\Rightarrow(1)$ belongs to $S(G)$ and has exactly the distinct eigenvalues $\lambda_1$, $\lambda_2$ and $\lambda_3$. This proves the last assertion.}

We complete the argument by proving $(1)\Rightarrow(3)$. 

Suppose, towards a contradiction, that $|V(H)|\ge4$ and that $H$ has at least two pendant vertices. All its pendant vertices have the same neighbor $u$, which is \chg{adjacent to every other vertex of $H$}. If $H$ is not a star, deleting $u$ and its pendant vertices leaves a nonempty graph. Lemma~\ref{lem:rigidity}\chg{, applied with $u$ as the first vertex and the pendant vertices of $H$ as the vertices of the block $D$,} implies that every \chg{matrix in $S(H)$} with at most three distinct eigenvalues has exactly three, and that every eigenvector for the middle eigenvalue vanishes at $u$. Thus statement 2 does not hold. Since statement 1 implies statement 2, statement 1 does not hold either.

If $H$ is a star, then $H=K_{1,r}$ for some $r\ge3$. Hence $G=0^r10^p1$, where $p\ge2$.
By \chg{Theorem~\ref{thm:fm64}}, $q(G)=4$. Thus statement 1 does not hold.
\end{proof}


\begin{theorem}\label{thm:main}
	Let $G=0^{m_t}1^{c_t}0^{m_{t-1}}1^{c_{t-1}}\cdots 0^{m_1}1^{c_1}$ be a connected threshold graph. Then $q(G)=4$ if and only if one of the following holds:
	\begin{enumerate}
		\item
		$t=2$, $c_1=c_2=1$, $m_1\ge2$ and $m_2\ge3$\chg{.}
		\item
		$t\ge3$, $c_1=c_2=1$ and $m_1,m_2\ge2$.
	\end{enumerate}
\end{theorem}

\begin{proof}
	\chg{By Theorem~\ref{thm:four},} $q(G)\le4$.	Stars satisfy $q(G)\le3$ \chg{by Theorem~\ref{thm:fm54}}, and so do connected threshold graphs with at most one pendant vertex \chg{by Theorems~\ref{thm:nopendant} and~\ref{thm:onependant}}. Thus, it suffices to consider $t\ge2$, $c_1=1$ and $m_1\ge2$.
	
	Let $H=0^{m_t}1^{c_t}\cdots0^{m_2}1^{c_2}$. Then \chg{$H$ is a connected threshold graph with at least two vertices and} $G=\chg{H0^{m_1}1}$\chg{. By the observation at the beginning of Section~\ref{sec:atmostone}, applied to $H$, if $H$ has at least three vertices, then it has at least two pendant vertices if and only if $c_2=1$ and $m_2\geq2$. By} Proposition~\ref{prop:extension}, $q(G)=4$ if and only if $|V(H)|\ge 4$ and $H$ has at least two pendant vertices. If $t=2$, this condition holds exactly when $c_2=1$ and $m_2\ge3$, since then $H=K_{1,m_2}$. If $t\ge3$, $H$ has at least two pendant vertices exactly when $c_2=1$ and $m_2\ge2$. In this case, $|V(H)|\ge4$. 
\end{proof}


\chg{We conclude this section with the consequence of our proofs stated in the Introduction, namely that every set of $q(G)$ real numbers is realized by some matrix in $S(G)$.}

\begin{corollary}\label{cor:prescribed}
\chg{Let $G$ be a connected threshold graph. Then any set of $q(G)$ real numbers is the set of distinct eigenvalues of some matrix in $S(G)$.}
\end{corollary}

\begin{proof}
\chg{If $q(G)=1$, then $G=K_1$ and the claim is immediate. If $q(G)=2$, then by Ahmadi \emph{et al.}~\cite[Lemma~2.3]{F2013} any two distinct real numbers are eigenvalues of some matrix in $S(G)$ with exactly two distinct eigenvalues. If $q(G)=4$, Theorem~\ref{thm:four} gives a matrix in $S(G)$ whose distinct eigenvalues lie in any prescribed set of four real numbers, and all four occur because this matrix has at least $q(G)$ distinct eigenvalues. Suppose that $q(G)=3$. If $G$ has no pendant vertex, the same argument applies with Theorem~\ref{thm:nopendant}. If $G$ has exactly one pendant vertex, the claim is part of Theorem~\ref{thm:onependant}. If $G$ has at least two pendant vertices and is not a star, it is part of Proposition~\ref{prop:extension}, applied as in the proof of Theorem~\ref{thm:main}. Finally, if $G$ is a star, then $G$ is a generalized star with $q(G)=3$, and the claim follows from the solution of the inverse eigenvalue problem for generalized stars~\cite[Theorem~8.6.1]{2018eigenvalues}.}
\end{proof}

\section{Concluding remarks}

\chg{Threshold graphs are one of the few classes of graphs for which $q(G)$ is known for every graph in the class, and in this class $q(G)$ is not determined by a single parameter of the graph. It is determined by combinatorial conditions on the lengths of the blocks of the creation sequence, and the three values $2$, $3$ and $4$ all occur.}
Algorithm~\ref{alg:q} summarizes this characterization, determining $q(G)$ directly from the lengths of the consecutive blocks of zeros and ones.

Two matrix-theoretic techniques play a central role in establishing this classification. The first involves constructing orthogonal matrices with prescribed nested supports through column extensions and rotations. Theorem~\ref{thm:nested} provides the key construction used to establish the sufficiency of the combinatorial conditions for $q(G)=2$ in Theorem~\ref{thm:combinatorial-threshold}. Consequently, the existence of a matrix with orthogonal columns and the required support structure is characterized by explicit inequalities involving the block lengths of the creation sequence.

The second technique involves bordering symmetric matrices, which provides a means of controlling eigenvalues and eigenvectors as vertices are added according to the creation sequence. This approach yields a new proof of the bound $q(G)\leq 4$. More precisely, Theorem~\ref{thm:four} constructs a matrix in $S(G)$ whose distinct eigenvalues belong to any prescribed set $\{\lambda_1,\lambda_2,\lambda_3,\lambda_4\}$, where $\lambda_1<\lambda_2<\lambda_3<\lambda_4$, and for which $\lambda_2$ is simple with a totally nonzero eigenvector. These additional spectral properties are then used in Theorems~\ref{thm:nopendant} and~\ref{thm:onependant} to establish that $q(G)\leq 3$ whenever $G$ has at most one pendant vertex. The bordering technique also leads to the spectral obstruction in Lemma~\ref{lem:rigidity}, which is applied in Proposition~\ref{prop:extension} to obtain the characterization of graphs satisfying $q(G)=4$ in Theorem~\ref{thm:main}.

An important aspect of the classification is the determination of the intermediate case $q(G)=3$. Unlike the extreme cases of $q(G)=2$ and $q(G)=4$, identifying this case requires combining the different parts of the characterization. In particular, once the creation sequence fails the conditions for $q(G)=2$, the results establishing an upper bound of three distinct eigenvalues identify broad families for which $q(G)=3$. For the remaining graphs, the characterization of the $q(G)=4$ case resolves the distinction. Thus, the $q(G)=3$ case emerges from the interaction between the orthogonal-matrix constructions, the bordering arguments, and the spectral obstructions, rather than from a separate eigenvalue computation. In addition, we highlight the critical case involving trace $T=3$ threshold graphs and provide an illustration of Algorithm~\ref{alg:q} for computing $q$ for this family. In the work ~\cite[Section 7]{fallat2022minimum} the minimum number of distinct eigenvalues for some families for trace $T=3$ threshold graphs were determined. For example, if $0^{m_3}10^{m_2}10^{m_1}1$ is the creation sequence of a trace $T=3$ threshold graph $G$, then following Algorithm~\ref{alg:q}, we have that 
$q(G)=2$ if and only if $c_1 \geq 2$, $m_1 \leq c_1-1$, $m_1+m_2 \leq c_1+c_2-1,$  and 
$m_1+m_2+m_3 \leq c_1+c_2+c_3$ and $q(G)=4$ if and only if $c_1=c_2=1$ and both $m_1, m_2\geq 2$. In all remaining cases, it follows $q(G)=3$, and we observe that these remaining cases also cover the conclusions from Theorem 7.1 (see line 28 of Algorithm~\ref{alg:q}) and Theorem 7.2  (see line 26 of Algorithm~\ref{alg:q})  \cite{fallat2022minimum}.
\bmsubsection*{Acknowledgments}
L.E.\ Allem and L.S.\ Sibemberg were partially supported by CNPq, Project 408180/2023-4, and by FAPERGS, Projects 24/2551-0002361-5, 25/2551-0002908-2 and 26/2551-9000451-9. S.M.\ Fallat was supported in part by an NSERC Discovery Research Grant, Application No.: RGPIN--2025-05272. J.\ Parenteau is partially supported by an NSERC PGSD scholarship and the University of Regina.
Parts of this work was presented by L.E. Allem at the 2026 ILAS Conference in Blacksburg, VA.
\bmsubsection*{Conflicts of Interest}
\chg{The authors declare no conflicts of interest.}

\bmsubsection*{Data Availability Statement}
\chg{Data sharing is not applicable to this article as no new data were created or analyzed in this study.}


\begin{thebibliography}{10}

\bibitem{ABIAD2023104}
Aida Abiad, Shaun~M. Fallat, Mark Kempton, Rupert~H. Levene, Polona Oblak,
  Helena {\v{S}}migoc, Michael Tait, and Kevin~N. {Vander Meulen}.
\newblock Bordering of symmetric matrices and an application to the minimum
  number of distinct eigenvalues for the join of graphs.
\newblock {\em Linear Algebra and its Applications}, 679:104--126, 2023.

\bibitem{F2013}
Bahman Ahmadi, Fatemeh Alinaghipour, Michael Cavers, Shaun Fallat, Karen
  Meagher, and Shahla Nasserasr.
\newblock Minimum number of distinct eigenvalues of graphs.
\newblock {\em ELA. The Electronic Journal of Linear Algebra [electronic
  only]}, 26:673--691, 04 2013.

\bibitem{allem2025minimum}
L~Emilio Allem, Carlos Hoppen, Jo{\~a}o Lazzarin, Lucas~Siviero Sibemberg, and
  Fernando~Colman Tura.
\newblock The minimum number of distinct eigenvalues of a threshold graph is at
  most 4.
\newblock {\em Linear Algebra and its Applications}, 726:32--53, 2025.

\bibitem{barrett2014small}
W.~Barrett, C.~G. Nelson, J.~H. Sinkovic, and T.~Yang.
\newblock The combinatorial inverse eigenvalue problem {II}: all cases for
  small graphs.
\newblock {\em Electronic Journal of Linear Algebra}, 27:742--778, 2014.

\bibitem{BARRETT2020276}
Wayne Barrett, Steve Butler, Shaun~M. Fallat, H.~Tracy Hall, Leslie Hogben,
  Jephian C.-H. Lin, Bryan~L. Shader, and Michael Young.
\newblock The inverse eigenvalue problem of a graph: Multiplicities and minors.
\newblock {\em Journal of Combinatorial Theory, Series B}, 142:276--306, 2020.

\bibitem{barrett2023regular}
Wayne Barrett, Shaun Fallat, Veronika Furst, Shahla Nasserasr, Brendan Rooney,
  and Michael Tait.
\newblock Regular graphs of degree at most four that allow two distinct
  eigenvalues.
\newblock {\em Linear Algebra and its Applications}, 679:127--164, 2023.

\bibitem{barrett2017generalizations}
Wayne Barrett, Shaun Fallat, H~Tracy Hall, Leslie Hogben, Jephian C-H Lin, and
  Bryan~L Shader.
\newblock Generalizations of the strong arnold property and the minimum number
  of distinct eigenvalues of a graph.
\newblock {\em The Electronic Journal of Combinatorics}, 24(2):P2--40, 2017.

\bibitem{leslie2018}
B.~Bjorkman, L.~Hogben, S.~Ponce, C.~Reinhart, and T.~Tranel.
\newblock Applications of analysis to the determination of the minimum number
  of distinct eigenvalues of a graph.
\newblock {\em Pure and Applied Functional Analysis}, 3(4):537--563, 2018.

\bibitem{fallatParenteau_2026}
Jane Breen, Shaun Fallat, and Johnna Parenteau.
\newblock Threshold graphs allow few distinct eigenvalues: A new approach,
  2026.
\newblock arXiv:2609.10623.

\bibitem{cheon1999possible}
Gi-Sang Cheon, Charles Johnson, Sang-Gu Lee, and Ethan Pribble.
\newblock The possible numbers of zeros in an orthogonal matrix.
\newblock {\em The Electronic Journal of Linear Algebra}, 5:19--23, 1999.

\bibitem{CHVATAL1977145}
V{\'a}clav Chv{\'a}tal and Peter~L. Hammer.
\newblock Aggregation of inequalities in integer programming.
\newblock In P.L. Hammer, E.L. Johnson, B.H. Korte, and G.L. Nemhauser,
  editors, {\em Studies in Integer Programming}, volume~1 of {\em Annals of
  Discrete Mathematics}, pages 145--162. Elsevier, 1977.

\bibitem{fallat2024johnson}
Shaun Fallat, Himanshu Gupta, Allen Herman, and Johnna Parenteau.
\newblock Minimum number of distinct eigenvalues of distance-regular and signed
  {J}ohnson graphs, 2024.
\newblock arXiv:2411.00250.

\bibitem{fallat2022minimum}
Shaun Fallat and Seyed~Ahmad Mojallal.
\newblock On the minimum number of distinct eigenvalues of a threshold graph.
\newblock {\em Linear Algebra and its Applications}, 642:1--29, 2022.

\bibitem{henderson1977graph}
Peter~B Henderson and Yechezkel Zalcstein.
\newblock A graph-theoretic characterization of the pv\_chunk class of
  synchronizing primitives.
\newblock {\em SIAM Journal on Computing}, 6(1):88--108, 1977.

\bibitem{hogben2022inverse}
Leslie Hogben, Jephian C-H Lin, and Bryan~L Shader.
\newblock {\em Inverse problems and zero forcing for graphs}, volume 270.
\newblock American Mathematical Society, 2022.

\bibitem{livro}
Carlos Hoppen, David~P Jacobs, and Vilmar Trevisan.
\newblock {\em Locating Eigenvalues in Graphs: Algorithms and Applications}.
\newblock Springer Nature, 2022.

\bibitem{horn2012matrix}
Roger~A Horn and Charles~R Johnson.
\newblock {\em Matrix analysis}.
\newblock Cambridge university press, 2012.

\bibitem{JT2011}
David~P. Jacobs and Vilmar Trevisan.
\newblock Locating the eigenvalues of trees.
\newblock {\em Linear Algebra Appl.}, 434(1):81--88, 2011.

\bibitem{ParterWiener03}
Charles~R. Johnson, Ant\'{o}nio~Leal Duarte, and Carlos~M. Saiago.
\newblock The {P}arter--{W}iener {T}heorem: Refinement and generalization.
\newblock {\em SIAM Journal on Matrix Analysis and Applications},
  25(2):352--361, 2003.

\bibitem{JOHNSON20027}
Charles~R. Johnson and Ant{\'o}nio Leal~Duarte.
\newblock On the possible multiplicities of the eigenvalues of a hermitian
  matrix whose graph is a tree.
\newblock {\em Linear Algebra and its Applications}, 348(1):7--21, 2002.

\bibitem{2018eigenvalues}
Charles~R Johnson and Carlos~M Saiago.
\newblock {\em Eigenvalues, multiplicities and graphs}, volume 211.
\newblock Cambridge University Press, 2018.

\bibitem{johnson2022inverse}
Charles~R Johnson and Tanay Wakhare.
\newblock The inverse eigenvalue problem for linear trees.
\newblock {\em Discrete Mathematics}, 345(4):112737, 2022.

\bibitem{DUARTE1989173}
Ant{\'o}nio Leal~Duarte.
\newblock Construction of acyclic matrices from spectral data.
\newblock {\em Linear Algebra and its Applications}, 113:173--182, 1989.

\bibitem{leal2002minimum}
Ant{\'o}nio Leal-Duarte and Charles~R Johnson.
\newblock On the minimum number of distinct eigenvalues for a symmetric matrix
  whose graph is a given tree.
\newblock {\em Mathematical Inequalities and Applications}, 5:175--180, 2002.

\bibitem{levene2022orthogonal}
Rupert~H Levene, Polona Oblak, and Helena {\v{S}}migoc.
\newblock Orthogonal symmetric matrices and joins of graphs.
\newblock {\em Linear Algebra and its Applications}, 652:213--238, 2022.

\bibitem{mahadev1995threshold}
Nadimpalli~VR Mahadev and Uri~N Peled.
\newblock {\em Threshold graphs and related topics}.
\newblock Elsevier, 1995.

\bibitem{Parter60}
S.~Parter.
\newblock On the eigenvalues and eigenvectors of a class of matrices.
\newblock {\em Journal of the Society for Industrial and Applied Mathematics},
  8(2):376--388, 1960.

\bibitem{WIENER1984}
Gerry Wiener.
\newblock Spectral multiplicity and splitting results for a class of
  qualitative matrices.
\newblock {\em Linear Algebra and its Applications}, 61:15--29, 1984.

\end{thebibliography}
\end{document}